\documentclass[EJP,preprint]{ejpecp}

\usepackage{bm}
\usepackage{mathrsfs}
\usepackage{enumitem}
\usepackage{xcolor}

\SHORTTITLE{Ergodicity of intrinsic $G$-Brownian motion}
\TITLE{Invariant sublinear expectations and ergodicity of intrinsic
$G$-Brownian motion on compact Riemannian manifolds}

\AUTHORS{%
  Chunrong~Feng\footnote{Department of Mathematical Sciences, Durham
    University, DH1 3LE, UK. \BEMAIL{chunrong.feng@durham.ac.uk}}%
  \and
  Huaizhong~Zhao\footnote{Department of Mathematical Sciences, Durham
    University, DH1 3LE, UK and School of Mathematics, Shandong
    University, Jinan 250100, China. \BEMAIL{huaizhong.zhao@durham.ac.uk}}%
}


\AMSSUBJ{60H10; 60J60; 58J65; 35K55; 37A25}

\newcommand{\R}{\mathbb R}
\newcommand{\E}{\mathbb E}
\newcommand{\Et}{\widetilde{\mathbb E}}

\newcommand{\Borel}{\mathcal B}
\newcommand{\osc}{\operatorname{osc}}
\newcommand{\tr}{\operatorname{tr}}
\newcommand{\Hess}{\operatorname{Hess}}

\hypersetup{
  colorlinks=true,linkcolor=black,citecolor=black,urlcolor=black,
  pdftitle={Invariant sublinear expectations and ergodicity of intrinsic G-Brownian motion on compact Riemannian manifolds},
  pdfauthor={Chunrong Feng and Huaizhong Zhao},
  pdfsubject={Invariant sublinear expectations and ergodicity of intrinsic G-Brownian motion on compact Riemannian manifolds},
  pdfkeywords={sublinear expectation, G-Brownian motion, compact Riemannian manifold, invariant expectation, ergodicity}
}

\ABSTRACT{
{%
{%
For intrinsic $G$-Brownian motion on a connected closed Riemannian
manifold \(M\), we characterize when normalized Riemannian volume gives the
invariant expectation. For a compact convex, orthogonally invariant and
uniformly elliptic set of covariance matrices, the invariant expectation
agrees with the volume mean on \(C(M)\) if and only if the set is a singleton.
This is also equivalent to linearity of the invariant expectation.
For \(\varphi\in C^{2,\alpha}(M)\), the difference between its invariant
expectation and its volume mean is the space-time integral of a
nonnegative defect of the generator evaluated at the evolving Hessian.}
Starting from horizontal development on the orthonormal frame bundle, we
establish a controlled representation and a stopped dynamic programming
principle for measurable terminal data. Positive-time regularisation and
parabolic Harnack inequalities for the upper and conjugate lower equations
yield uniform exponential convergence to the unique invariant sublinear
expectation for every bounded Borel function on \(M\). 
On the completion of bounded Borel cylinder functions, the associated stationary system is ergodic.
{%
If the covariance set contains two matrices with different traces, the
volume mean lies strictly between the lower and upper invariant expectations
for every bounded Borel function that is not almost everywhere constant
with respect to volume. On the round two-sphere, we exhibit a nonsingleton
covariance set of fixed trace for which both invariant expectations of
the height function equal its volume mean.}
}
}

\begin{document}

\tableofcontents

\section{Introduction}

{%
Yosida's early work established diffusion semigroups on compact
Riemannian spaces \cite{Yosida1949} and a heat-semigroup ergodic
theorem \cite{Yosida1951}. In degree zero, the latter identifies
the limiting projection onto harmonic functions, which are constant
when the manifold is connected and compact. For the classical
Brownian semigroup generated by \(\frac12\Delta_M\), normalized
Riemannian volume is the unique invariant probability measure, and
the corresponding stationary Brownian motion is ergodic; see also
\cite[Chapter~4]{Hsu2002}.

{Sublinear expectations provide a framework for
probability uncertainty. Their upper-expectation viewpoint is related
to the theory of coherent risk measures of Artzner, Delbaen, Eber
and Heath \cite{ArtznerDelbaenEberHeath1999} and the broader convex
risk measures studied by F\"ollmer and Schied
\cite{FollmerSchied2002}. Peng \cite{Peng2007} introduced
$G$-expectation and $G$-Brownian motion to describe volatility
uncertainty, and Denis, Hu and Peng \cite{DenisHuPeng2011}
developed its representation by families of adapted volatility
laws. Building on the stochastic-development approach of Eells
and Elworthy \cite{EellsElworthy1971,Elworthy1982}, Geng, Qian
and Yang \cite{GengQianYang2014} constructed intrinsic
$G$-Brownian motion on Riemannian manifolds through horizontal
rough-path development. For orthogonally invariant covariance
uncertainty, they proved that the law of the projected process is
independent of the initial orthonormal frame and that its semigroup
solves \(\partial_tu=G(\Hess u)\) in the viscosity sense.

On a connected closed Riemannian manifold \(M\), Brownian motion run
at any fixed speed \(r>0\) has generator \(\tfrac r2\Delta_M\) and
preserves normalized Riemannian volume \(\mu\). Under scalar
volatility uncertainty, the speed can be chosen adaptively from an
interval \([\underline\sigma^2,\overline\sigma^2]\). If
\(0<\underline\sigma<\overline\sigma\), the volume mean of every
nonconstant \(\varphi\in C^{2,\alpha}(M)\), \(0<\alpha<1\), lies
strictly between its lower and upper invariant expectations.
{%
Feng and Zhao \cite[Theorems~4.3 and~4.6]{FengZhao2021} studied the
invariant expectation on \(S^1\) and established ergodicity. Their
Remark~4.4(i) identifies this expectation with the normalized Lebesgue
mean. For a nontrivial volatility interval, Zhao and Zhao
\cite[Section~4.1, equations~(4.11)--(4.14)]{ZhaoZhao2026} proved
that the Lebesgue mean of every nonconstant
\(\varphi\in C^{2,\alpha}(S^1)\) lies strictly between its lower and
upper invariant expectations.}
Corollary~\ref{cor:strict-mean} extends these inequalities to every
connected closed Riemannian manifold.

This scalar case raises a more general question. To what extent does
Yosida's classical ergodic picture persist for intrinsic
\(G\)-Brownian motion under matrix-valued covariance uncertainty?
Does the nonlinear semigroup converge to a unique invariant
sublinear expectation, and is the associated stationary system
ergodic? Under what conditions does this expectation agree with
integration against \(\mu\) for every \(\varphi\in C(M)\)?

On \(S^1\), Zhao and Zhao proved uniform exponential convergence
by coupling \cite[Section~4.1, proof of Theorem~4.2]{ZhaoZhao2026}.
Our main geometric result, Theorem~\ref{thm:volume-iff-linear},
characterizes agreement with volume on every connected closed Riemannian
manifold \(M\). For a compact convex, orthogonally invariant and uniformly
elliptic covariance family \(\Sigma\), the invariant expectation \(\Et_G\)
agrees with normalized Riemannian volume \(\mu\) on all of \(C(M)\) if
and only if \(\Sigma=\{qI_d\}\) for some \(q>0\). These conditions are
also equivalent to linearity of \(\Et_G\) on \(C(M)\).

Normalized volume lies between the lower and upper invariant
expectations on \(B_b(M)\). For smooth functions we can compute
the difference from the volume mean. Orthogonal averaging gives
\(qI_d\in\Sigma\) for some \(q>0\), so
\(\mathcal N_G(A):=G(A)-\tfrac q2\tr A\) is nonnegative.
For \(\varphi\in C^{2,\alpha}(M)\), \(0<\alpha<1\),
Proposition~\ref{prop:volume-evolution} gives
\begin{equation}\label{eq:intro-mean}
 \Et_G[\varphi]-\int_M\varphi\,d\mu
 =
 \int_0^\infty\!\int_M
       \mathcal N_G(\Hess T_t\varphi)\,d\mu\,dt.
\end{equation}
If \(\Sigma\) contains a matrix other than \(qI_d\), there is a
symmetric matrix \(A\) with \(\mathcal N_G(A)>0\). In normal
coordinates we realize \(A\) as the Hessian of a smooth function
at one point. The defect is then positive on a neighbourhood and
nonnegative elsewhere. It follows that
\(t\mapsto\int_M T_t\varphi\,d\mu\) has strictly positive right
derivative at zero for this choice of \(\varphi\).

In classical ergodic theory, Birkhoff's theorem identifies stationary
time averages with the equilibrium mean for an ergodic system
\cite{Birkhoff1931}. For dissipative Euclidean \(G\)-diffusions, Hu,
Li, Wang and Zheng \cite{HuLiWangZheng2015} distinguish the
invariant expectation, obtained as the limit of the semigroup, from
the ergodic expectation, obtained by taking the sublinear expectation
of a time average and then letting its time horizon tend to infinity.
They exhibit a \(G\)-Ornstein--Uhlenbeck process for which these
functionals differ. Here \(\Et_G[\varphi]\) denotes the semigroup limit. Ergodicity refers
to the invariant events of the associated stationary system in the
sense of Feng and Zhao \cite{FengZhao2021}.

Zhao and Zhao \cite{ZhaoZhao2026} also used a nonlinear Harris
theorem to treat a class of weakly dissipative Euclidean \(G\)-SDEs. Their
weighted-contraction preprint \cite{ZhaoZhaoHarris2026} derives
positive-time regularisation from stopped dynamic programming and
applies Harnack inequalities to the upper and conjugate lower
equations to obtain local oscillation contraction. For the intrinsic
process of Geng, Qian and Yang, we construct a strong-control
representation on the orthonormal frame bundle and prove the stopped
dynamic programming principle for bounded upper semianalytic terminal
data. In local coordinates the controlled frame equations give
ellipticity and drift bounds uniform over a finite atlas. This yields
positive-time regularisation for all bounded Borel functions.}

{Compactness gives finite diameter, and connectedness allows us to
chain the two intrinsic Harnack inequalities along a minimizing
geodesic between any two points. The constants are uniform in the
starting point and no sign condition on sectional curvature is
required.} Applying both inequalities to the
two ends of the range of $T_t\varphi$ gives strict spatial
oscillation contraction.  Consequently, for some $C\geq1$ and
$\gamma>0$,
\[
 \|T_t\varphi-\Et_G[\varphi]\|_\infty
 \leq Ce^{-\gamma t}\osc(\varphi),
 \qquad t\geq0,\quad\varphi\in B_b(M).
\]
The limit $\Et_G$ is the unique invariant sublinear expectation on
$B_b(M)$.  The associated canonical stationary system is ergodic on
{the completion of the bounded Borel cylinder functions
described in Lemma~\ref{lem:stationary-borel-cylinders}.}  The argument uses no common transition-density
minorisation for the family of progressively controlled diffusions.

Section~\ref{sec:background} recalls sublinear ergodicity and the
intrinsic manifold construction.  The subsequent sections develop
the control representation, positive-time regularisation, and the
Harnack--oscillation proof of exponential convergence.  Finally,
Section~\ref{sec:volume} establishes the volume comparison and
examines the circle and sphere examples.
}

\section{Some preliminaries}
\label{sec:background}

\subsection{Sublinear expectations and ergodicity}

Let $(\Omega,\mathcal F)$ be a measurable space, and let $\mathcal D$ be a
linear space of bounded $\mathcal F$-measurable functions containing the
constants.

\begin{definition}[Sublinear expectation]
A functional $\mathcal E:\mathcal D\to\R$ is a \emph{sublinear expectation}
if, for all $\xi,\eta\in\mathcal D$ and $\lambda\geq0$,
\begin{enumerate}[label=\textup{(\roman*)}]
 \item $\xi\leq\eta$ implies $\mathcal E[\xi]\leq\mathcal E[\eta]$;
 \item $\mathcal E[c]=c$ for every constant $c$;
 \item $\mathcal E[\xi+\eta]\leq\mathcal E[\xi]+\mathcal E[\eta]$;
 \item $\mathcal E[\lambda\xi]=\lambda\mathcal E[\xi]$.
\end{enumerate}
The conjugate lower expectation is
\[
 \underline{\mathcal E}[\xi]:=-\mathcal E[-\xi].
\]
The quadruple $(\Omega,\mathcal F,\mathcal D,\mathcal E)$ is called a
\emph{sublinear expectation space}.
\end{definition}

{For \(\xi,\eta\in\mathcal D\), subadditivity gives the first inequality
below, and monotonicity and preservation of constants give the second.
\[
 \mathcal E[\xi]-\mathcal E[\eta]
 \leq \mathcal E[\xi-\eta]
 \leq \|\xi-\eta\|_\infty.
\]
Interchanging \(\xi\) and \(\eta\) yields}
\begin{equation}\label{eq:E-Lipschitz}
 |\mathcal E[\xi]-\mathcal E[\eta]|
 \leq\|\xi-\eta\|_\infty,
 \qquad \xi,\eta\in\mathcal D.
\end{equation}

We recall the invariant-set definition of Feng and Zhao
\cite[Definitions~2.5, 3.13 and 3.14]{FengZhao2021}. Let
$(\Omega,\mathcal F,\mathcal D,\mathcal E)$ be a sublinear expectation space
in which indicators of sets in $\mathcal F$ belong to $\mathcal D$.

\begin{definition}
A family $(\theta_t)_{t\in\mathbb R}$ of measurable maps
$\theta_t:\Omega\to\Omega$ is an
\emph{expectation-preserving sublinear dynamical system} if
$\xi\circ\theta_t\in\mathcal D$ for every $\xi\in\mathcal D$ and
$t\in\mathbb R$, and
\[
 \theta_0=I,\qquad
 \theta_{t+s}=\theta_t\circ\theta_s,\qquad
 \mathcal E[\xi\circ\theta_t]=\mathcal E[\xi]
\]
for all $s,t\in\mathbb R$ and $\xi\in\mathcal D$.
A set $A\in\mathcal F$ is invariant if
\begin{equation*}
 \theta_t^{-1}A=A,\qquad t\in\mathbb R.
\end{equation*}
The system is \emph{ergodic} if every invariant set $A$ satisfies
\begin{equation}\label{eq:sublinear-ergodicity}
 \mathcal E[I_A]=0
 \qquad\text{or}\qquad
 \mathcal E[I_{A^c}]=0.
\end{equation}
\end{definition}

\begin{remark}
{%
An upper expectation may satisfy
\(\mathcal E[I_A]=\mathcal E[I_{A^c}]=1\). Thus the classical
condition \(\mathcal E[I_A]\in\{0,1\}\) does not express
indecomposability. Condition \eqref{eq:sublinear-ergodicity}
requires one of the two invariant pieces to be polar.
For the canonical stationary system constructed in Section~\ref{sec:main}, the
invariant-event alternative is formulated for indicator elements of
the completed cylinder space, as specified in Corollary~\ref{thm:ergodic}.
}
\end{remark}

\subsection{Sublinear Markov semigroups and invariant expectations}

Let $(E,\Borel(E))$ be a measurable space, and let $B_b(E)$ denote the bounded
Borel functions on $E$. We now specialise the domain of a sublinear
expectation to $B_b(E)$.

\begin{definition}
A family $(T_t)_{t\geq0}$ of maps $T_t:B_b(E)\to B_b(E)$ is a
\emph{sublinear Markov semigroup} if, for each $(t,x)$, the map
$\varphi\mapsto T_t\varphi(x)$ is a sublinear expectation, and
\[
 T_0=I,\qquad T_{t+s}=T_tT_s.
\]
This is Definition~4.1 of \cite{Peng2005}, written on a general measurable
state space.
\end{definition}

When $E$ is a metric space, Feng and Zhao call $(T_t)$
\emph{stochastically continuous} if, for every $x\in E$ and $\delta>0$,
\begin{equation*}
 T_t I_{E\setminus B(x,\delta)}(x)\longrightarrow0
 \qquad\text{as }t\downarrow0.
\end{equation*}
This implies $T_t f(x)\to f(x)$ for $f\in C_b(E)$.

\begin{definition}
A sublinear expectation $\Et:B_b(E)\to\R$ is invariant for $(T_t)$ if
\begin{equation*}
 \Et[T_t\varphi]=\Et[\varphi],
 \qquad t\geq0,\quad \varphi\in B_b(E).
\end{equation*}
\end{definition}

{%
In the continuous-path setting below, the canonical construction
of \cite{FengZhao2021} associates with an invariant $\Et$ a
stationary expectation
$\widehat{\mathbb E}^{\,\Et}$ on the two-sided path space
$\widehat\Omega=C(\mathbb R;E)$, with shifts
\[
 (\widehat\theta_t\omega)(s)=\omega(t+s).
\]
It satisfies
\(\widehat{\mathbb E}^{\,\Et}[\xi\circ\widehat\theta_t]
=\widehat{\mathbb E}^{\,\Et}[\xi]\) on its shift-stable
domain $\widehat{\mathcal D}$.
}

\begin{definition}
An invariant sublinear expectation $\Et$ is \emph{ergodic with respect to}
$(T_t)$ if the canonical stationary system
\[
 \bigl(\widehat\Omega,\widehat{\mathcal D},
       \widehat{\mathbb E}^{\,\Et},
       (\widehat\theta_t)_{t\in\mathbb R}\bigr)
\]
is ergodic in the sense of \eqref{eq:sublinear-ergodicity} on its
specified domain of invariant events.
\end{definition}

\begin{remark}
{Ergodicity concerns the pair $((T_t),\Et)$;
when $\Et$ is unique, we also call $(T_t)$ ergodic.}
\end{remark}

For a bounded function $\varphi$ define
\[
 \osc(\varphi):=\sup_E\varphi-\inf_E\varphi.
\]
{Monotonicity and preservation of constants give}
\begin{equation}\label{eq:osc-nonexpansive}
 \osc(T_t\varphi)\leq\osc(\varphi).
\end{equation}

Feng and Zhao \cite[Theorem~3.22]{FengZhao2021} give a criterion
for ergodicity in terms of invariant functions of the semigroup,
assuming stochastic continuity of the canonical process.
Here we prove ergodicity directly: on the completion of the bounded
Borel cylinder functions constructed in
Lemma~\ref{lem:stationary-borel-cylinders},
Corollary~\ref{thm:ergodic} shows that for every shift-invariant
indicator, either the indicator or its complement has zero upper
expectation.

We shall also use the conjugate lower semigroup, defined by
\[
    \underline{T}_t\varphi := -T_t(-\varphi),
    \qquad t\geq 0,\quad \varphi\in B_b(E).
\]
Each \(\underline{T}_t\) is monotone, constant preserving,
positively homogeneous and superadditive, and
\(\underline{T}_{t+s}=\underline{T}_t\circ\underline{T}_s\).
For the intrinsic \(G\)-Brownian semigroup considered below,
\(\underline{T}_t\) corresponds to the dual operator
\(G_*(A):=-G(-A)\).

\subsection{Intrinsic \texorpdfstring{$G$}{G}-Brownian motion on a compact manifold}
\label{sec:geometry}

Let $(M,g)$ be a connected, compact, smooth Riemannian manifold without
boundary, of dimension $d$.  Denote by $\mathbb S(d)$ the real symmetric
$d\times d$ matrices, by $\mathbb S_+(d)$ the nonnegative definite ones, and by $O(d)$ the real orthogonal $d\times d$ matrices.

\begin{assumption}
\label{ass:G}
Let $\Sigma\subset\mathbb S_+(d)$ be nonempty, compact and convex and assume that:
\begin{enumerate}[label=\textup{(\roman*)}]
 \item \emph{Orthogonal invariance of the set:} for every
 $R\in O(d)$,
 \[
  R\Sigma R^{\mathsf T}=\Sigma.
 \]

 \item \emph{Uniform ellipticity and boundedness:} there are constants
 $0<\lambda\leq\Lambda<\infty$ such that every $Q\in\Sigma$ satisfies
 \begin{equation}\label{eq:Sigma-elliptic}
  \lambda I_d\leq Q\leq\Lambda I_d.
 \end{equation}
\end{enumerate}
Define
\begin{equation}\label{eq:G-Sigma}
 G(A):=\frac12\sup_{Q\in\Sigma}\tr(QA),
 \qquad A\in\mathbb S(d).
\end{equation}
\end{assumption}

The orthogonal invariance gives
\begin{equation}\label{eq:G-orthogonal}
 G(R^{\mathsf T}AR)=G(A),
 \qquad A\in\mathbb S(d),\quad R\in O(d).
\end{equation}
The two-sided covariance bounds in
\eqref{eq:Sigma-elliptic} are equivalent to the following uniform
ellipticity estimate for \(G\).
\begin{equation}\label{eq:G-uniform-elliptic}
 \frac\lambda2\tr P
 \leq G(A+P)-G(A)
 \leq\frac\Lambda2\tr P,
 \qquad P\geq0.
\end{equation}
{%
Indeed, \eqref{eq:Sigma-elliptic} gives
\(\lambda\tr P\leq\tr(QP)\leq\Lambda\tr P\) for
every \(Q\in\Sigma\) and \(P\geq0\). Taking suprema proves
the upper bound in \eqref{eq:G-uniform-elliptic}; for the lower
bound, use a maximizer \(Q_A\in\Sigma\) for \(G(A)\), which
exists by compactness. Conversely, apply
\eqref{eq:G-uniform-elliptic} with \(A=0\) and \(A=-P\), then
take \(P=vv^{\mathsf T}\). The resulting bounds on
\(v^{\mathsf T}Qv\) for every \(v\) and \(Q\in\Sigma\) give
\eqref{eq:Sigma-elliptic}.
}

{%
For \(f\in C^2(M)\), the Riemannian Hessian is
\(\Hess_xf(X,Y)=X(Yf)-(\nabla_XY)f\), where \(\nabla\) is
the Levi--Civita connection. In coordinates,
\((\Hess f)_{ij}=\partial_{ij}f-\Gamma_{ij}^{k}\partial_kf\).
For time-dependent \(u\), \(\Hess u(t,x)\) denotes the
spatial Hessian. If \(e=(e_1,\ldots,e_d)\) is an orthonormal
frame at \(x\), put
\[
 [\Hess u(t,x)]_e
 :=\bigl(\Hess_x(u(t,\cdot))(e_i,e_j)\bigr)_{i,j=1}^d.
\]
By \eqref{eq:G-orthogonal},
\(G(\Hess u)(t,x):=G([\Hess u(t,x)]_e)\) is independent
of the chosen frame.
}

{%
The orthonormal frame bundle of \(M\) is defined by
\[
 O(M)
 :=
 \left\{
  (x,e_1,\ldots,e_d):
  x\in M,\ e_i\in T_xM,\
  g_x(e_i,e_j)=\delta_{ij}
 \right\},
\]
with bundle projection
\[
 \pi:O(M)\to M,\qquad
 \pi(x,e_1,\ldots,e_d)=x.
\]
Here \(g_x\) is the Riemannian inner product on \(T_xM\).
For \(\xi=(x,e_1,\ldots,e_d)\in O(M)\), we also regard
\(\xi\) as the linear isometry
\[
 \xi:\mathbb R^d\longrightarrow T_xM,
 \qquad
 \xi v=\sum_{i=1}^d v^i e_i,
 \quad v=(v^1,\ldots,v^d)\in\mathbb R^d.
\]
The fibre \(O_x(M):=\pi^{-1}(\{x\})\) is an
\(O(d)\)-torsor. As a locally trivial bundle with compact base
and compact fibre, \(O(M)\) is compact. Its smooth horizontal fields
are therefore complete, so horizontal development does not
explode.
}

{%
At each frame \(\xi=(x,e_1,\ldots,e_d)\in O(M)\), the Levi--Civita
connection defines a horizontal subspace \(\mathcal H_\xi O(M)\).
The map
\[
 d\pi_\xi:T_\xi O(M)\longrightarrow T_xM
\]
is the differential of \(\pi\) at \(\xi\). Its restriction to
\(\mathcal H_\xi O(M)\) is an isomorphism onto \(T_xM\).
The canonical horizontal fields \(H_1,\ldots,H_d\) are defined
by requiring \(H_i(\xi)\) to be the unique horizontal vector with
\[
 d\pi_\xi\bigl(H_i(\xi)\bigr)=e_i,
 \qquad i=1,\ldots,d.
\]
Equivalently, \(H_i(\xi)\) moves the base point in the
direction \(e_i\) while parallel transporting the frame.
}

{%
The construction of Geng, Qian and Yang uses the invariant group
\(I(G):=\{R\in GL(d,\mathbb R):G(R^{\mathsf T}AR)=G(A)
\text{ for every }A\in\mathbb S(d)\}\)
\cite[Definition~7]{GengQianYang2014}. By \eqref{eq:G-orthogonal},
\(O(d)\subseteq I(G)\). Fix a unit vector \(e\in\mathbb R^d\) and set
\(c:=G(ee^{\mathsf T})\geq\lambda/2>0\) by \eqref{eq:Sigma-elliptic}.
Orthogonal invariance and positive homogeneity give
\(G(vv^{\mathsf T})=c|v|^2\) for every \(v\in\mathbb R^d\).
Thus, for \(R\in I(G)\),
\[
 c|R^{\mathsf T}v|^2
 =G(R^{\mathsf T}vv^{\mathsf T}R)
 =G(vv^{\mathsf T})
 =c|v|^2.
\]
Hence \(R^{\mathsf T}\) preserves the Euclidean norm, so \(R\in O(d)\).
This proves \(I(G)=O(d)\) under Assumption~\ref{ass:G}.}

{%
For the Euclidean $G$-Brownian motion $B$ associated with
\eqref{eq:G-Sigma}, consider the horizontal rough/Stratonovich equation
\begin{equation}\label{eq:horizontal-SDE}
 dU_t=H_a(U_t)\circ dB_t^a,
 \qquad U_0=\xi\in O_x(M),
\end{equation}
with summation over $a$, and set $X_t^x:=\pi(U_t)$.
By \cite{GengQianYang2014}, the law of $X_t^x$ is independent
of the initial frame $\xi\in O_x(M)$.
}

For $\varphi\in C(M)$ define
\begin{equation*}
 T_t\varphi(x):=\E^G[\varphi(X_t^x)].
\end{equation*}
Then \(u(t,x):=T_t\varphi(x)\) solves
\begin{equation}\label{eq:manifold-PDE}
 \partial_tu=G(\Hess u),
 \qquad u(0,\cdot)=\varphi,
\end{equation}
{%
in the viscosity sense {\cite[Theorem~14]{GengQianYang2014}}.
The spatial derivatives are those of smooth test functions
touching $u$; see \cite{AzagraFerreraSanz2008} for the
manifold viscosity framework.
}

\section{Control representation and dynamic programming}

{%
Let \(\Omega^0=C_0([0,\infty);\mathbb R^d)\), let \(P_0\)
be Wiener measure, and let \(W\) be the coordinate process.
Let \(\mathcal F^0\) be the \(P_0\)-completion of the Borel
\(\sigma\)-algebra on \(\Omega^0\), and let
\(\mathbb F^0=(\mathcal F_t^0)_{t\geq0}\) be the usual
augmentation of the natural filtration of \(W\).
}
For $t>0$, let
$\mathcal A_t$ be the family of progressively measurable matrix-valued
controls $\theta=(\theta_s)_{0\leq s\leq t}$ satisfying
\[
    Q_s^\theta:=\theta_s\theta_s^{\mathsf T}\in\Sigma,
    \qquad ds\times dP_0\text{-a.e.},
\]
where $\Sigma\subset S_+(d)$ is assumed to be orthogonally invariant:
\begin{equation}\label{eq:orthogonal-invariance}
    R\Sigma R^{\mathsf T}=\Sigma,
    \qquad R\in O(d).
\end{equation}

For $v\in\mathbb{R}^d$, let $H_v(\xi)$ be the unique horizontal vector at
$\xi$ such that
\[
    d\pi_\xi\bigl(H_v(\xi)\bigr)=\xi v.
\]
The notation \((\rho_R)_*\) denotes the pushforward, or differential,
of the right action $R\in O(d)$
\[
    \rho_R:O(M)\longrightarrow O(M),
    \qquad
    \rho_R(\xi)=\xi R=\xi\circ R.
\]
More precisely, at \(\xi\in O(M)\),
\[
    (\rho_R)_*
    =
    d\rho_R\big|_\xi:
    T_\xi O(M)\longrightarrow T_{\xi R}O(M).
\]
If \(V\in T_\xi O(M)\) is represented by a smooth curve
\(\xi(s)\in O(M)\) satisfying
\[
    \xi(0)=\xi,
    \qquad
    \dot{\xi}(0)=V,
\]
then
\[
    (\rho_R)_*V
    =
    \left.\frac{d}{ds}\right|_{s=0}
    \rho_R(\xi(s))
    =
    \left.\frac{d}{ds}\right|_{s=0}
    \bigl(\xi(s)R\bigr)
    \in T_{\xi R}O(M).
\]
Since the right action does not change the base point, we have
\[
    \pi\circ\rho_R=\pi.
\]

Define
\[
    B_s^\theta=\int_0^s\theta_r\,dW_r.
\]
For $\xi\in O(M)$ and $\theta\in\mathcal A_t$, let
$U^{\xi,\theta}$ solve the controlled horizontal Stratonovich equation
\begin{equation*}
    dU_s^{\xi,\theta}
      =H_a(U_s^{\xi,\theta})\circ dB_s^{\theta,a},
    \qquad U_0^{\xi,\theta}=\xi.
\end{equation*}
and set
\[
 X_s^{\xi,\theta}:=\pi(U_s^{\xi,\theta}).
\]
For a bounded measurable \(\varphi\), define the value function
on the frame bundle by
\begin{equation}\label{eq:frame-value}
 \mathcal T_t\varphi(\xi)
 :=
 \sup_{\theta\in\mathcal A_t}
 E_{P_0}\bigl[
  \varphi(\pi(U_t^{\xi,\theta}))
 \bigr].
\end{equation}
\begin{proposition}\label{prop:frame-independence}
Let \(x\in M\), \(\xi\in O_x(M)\), and \(R\in O(d)\). Then
\[
    \mathcal T_t\varphi(\xi R)
    =
    \mathcal T_t\varphi(\xi).
\]
Consequently, \(\mathcal T_t\varphi\) is constant on each fibre
\(O_x(M)\). Therefore, the operator
\begin{equation}\label{eq:manifold-semigroup}
    V_t\varphi(x)
    :=
    \mathcal T_t\varphi(\xi),
    \qquad \xi\in O_x(M),
\end{equation}
is well-defined and independent of the choice of the initial
orthonormal frame \(\xi\).
\end{proposition}

\begin{proof}
By \cite[Theorem~13]{GengQianYang2014}, the horizontal distribution
is invariant under the right action of the structure group, and the
restriction
\[
    d\pi_\xi\big|_{\mathcal H_\xi O(M)}
    :
    \mathcal H_\xi O(M)
    \longrightarrow
    T_{\pi(\xi)}M
\]
is an isomorphism. Although Theorem~13 is stated on the total frame
bundle ${\cal F}(M)$, it restricts to \(O(M)\) because the Levi--Civita connection preserves orthonormal frames.

Let
\[
    \rho_R:O(M)\longrightarrow O(M),
    \qquad
    \rho_R(\xi)=\xi R,
\]
where \(R\in O(d)\). The invariance of the horizontal distribution
implies that
\[
    (\rho_R)_*H_v(\xi)
    \in
    \mathcal H_{\xi R}O(M).
\]
Its projection is,
\[
\begin{aligned}
    d\pi_{\xi R}\bigl((\rho_R)_*H_v(\xi)\bigr)
      &=d\pi_\xi\bigl(H_v(\xi)\bigr) \\
      &=\xi v \\
      &=(\xi R)(R^{\mathsf T}v)\\
      &=d\pi_{\xi R}
    \bigl(H_{R^{\mathsf T}v}(\xi R)\bigr).
\end{aligned}
\]
Thus,
\[
    (\rho_R)_*H_v(\xi)
    \quad\text{and}\quad
    H_{R^{\mathsf T}v}(\xi R)
\]
are both horizontal vectors at \(\xi R\), and they have the same
projection onto \(T_xM\). Since
\[
    \left.d\pi_{\xi R}\right|_{\mathcal H_{\xi R}O(M)}
    :
    \mathcal H_{\xi R}O(M)
    \longrightarrow T_xM
\]
is injective, the two horizontal vectors must be equal. 
It follows that
\begin{equation*}
    (\rho_R)_*H_v(\xi)=H_{R^{\mathsf T}v}(\xi R).
\end{equation*}
Define
\[
    H_a(\xi):=H_{\varepsilon_a}(\xi),
    \qquad a=1,\ldots,d,
\]
where \(\varepsilon_a\) is the \(a\)-th standard basis vector of
\(\mathbb R^d\).
It follows that
\[
    (\rho_R)_*H_a(\xi)
    =
    H_{R^{\mathsf T}\varepsilon_a}(\xi R).
\]
Since
\[
    (R^{\mathsf T})_{ba}=R_{ab},
\]
we have
\[
    R^{\mathsf T}\varepsilon_a
    =
    \sum_{b=1}^d R_{ab}\varepsilon_b.
\]
Note now for each fixed frame \(\eta\in O(M)\), the map
\[
    v\longmapsto H_v(\eta)
\]
is linear, as
\[
    H_v(\eta)
    =
    \left(
        \left.d\pi_\eta\right|_{\mathcal H_\eta O(M)}
    \right)^{-1}(\eta v),
\]
is a composition of linear maps. It follows that
\[
\begin{aligned}
    H_{R^{\mathsf T}\varepsilon_a}(\xi R)
    &=
    H_{\sum_{b=1}^dR_{ab}\varepsilon_b}(\xi R) \\
    &=
    \sum_{b=1}^dR_{ab}
    H_{\varepsilon_b}(\xi R) \\
    &=
    \sum_{b=1}^dR_{ab}H_b(\xi R).
\end{aligned}
\]
Therefore, we obtain the equivariance of the canonical horizontal vector fields
\begin{equation}\label{eq:horizontal-equivariance-components}
(\rho_R)_*H_a(\xi) =
        \sum_{b=1}^dR_{ab}H_b(\xi R).
\end{equation}

Fix $\theta\in\mathcal A_t$ and define
\[
    \tilde U_s:=\rho_R(U_s^{\xi,\theta})=U_s^{\xi,\theta}R.
\]
Applying the Stratonovich chain rule and
\eqref{eq:horizontal-equivariance-components}, we obtain
\[
\begin{aligned}
    d\tilde U_s
    &=
    d\bigl(\rho_R(U_s^{\xi,\theta})\bigr) 
    =
    (\rho_R)_{*}\,dU_s^{\xi,\theta} =
    (\rho_R)_{*}H_a(U_s^{\xi,\theta})\circ dB_s^{\theta,a}\\
    &=
    \sum_{a=1}^d\sum_{b=1}^d
    R_{ab}H_b(U_s^{\xi,\theta}R)\circ dB_s^{\theta,a} \\
    &=
    \sum_{a=1}^d\sum_{b=1}^d
    R_{ab}H_b(\tilde U_s)\circ dB_s^{\theta,a} \\
    &=
    \sum_{b=1}^dH_b(\tilde U_s)\circ
    \left(\sum_{a=1}^dR_{ab}\,dB_s^{\theta,a}\right).
\end{aligned}
\]
Define the rotated driver by
\[
    \widetilde B_s:=R^{\mathsf T}B_s^\theta
      =\int_0^s R^{\mathsf T}\theta_r\,dW_r.
\]
Consequently,
\[\begin{aligned}
 d\tilde U_s
        =
        \sum_{b=1}^dH_b(\tilde U_s)\circ d\widetilde B_s^b,
        \qquad
        \tilde U_0=\xi R.
\end{aligned}\]
Thus the rotated control is
\[
    \widetilde\theta_s:=R^{\mathsf T}\theta_s,
\]
and its covariance satisfies
\begin{equation*}
    Q_s^{\widetilde\theta}
      =\widetilde\theta_s\widetilde\theta_s^{\mathsf T}
      =R^{\mathsf T}Q_s^\theta R.
\end{equation*}
Because \eqref{eq:orthogonal-invariance} holds for every orthogonal matrix, it
also gives
\[
    R^{\mathsf T}\Sigma R=\Sigma.
\]
Therefore \(\widetilde\theta\in\mathcal A_t\). The map
\[
 \theta\longmapsto\widetilde\theta:=R^{\mathsf T}\theta
\]
is a bijection of \(\mathcal A_t\), with inverse
\(\widetilde\theta\longmapsto R\widetilde\theta\).

The process $\tilde U$ starts from $\xi R$ and solves the horizontal equation driven
by $B^{\widetilde\theta}$.  By uniqueness,
\begin{equation*}
    U_s^{\xi R,R^{\mathsf T}\theta}
      =U_s^{\xi,\theta}R.
\end{equation*}
Since the right action changes only the frame and not its base point,
consequently,
\begin{equation}\label{eq:projected-solutions-agree}
    \pi\bigl(U_t^{\xi R,R^{\mathsf T}\theta}\bigr)
      =\pi\bigl(U_t^{\xi,\theta}\bigr).
\end{equation}

Using the bijection \(\theta\mapsto R^{\mathsf T}\theta\) and
\eqref{eq:projected-solutions-agree}, we conclude that
\begin{align*}
    \mathcal T_t\varphi(\xi R)
      &=\sup_{\widetilde\theta\in\mathcal A_t}
          E_{P_0}\!\left[\varphi\!\left(
             \pi(U_t^{\xi R,\widetilde\theta})\right)\right] \\
      &=\sup_{\theta\in\mathcal A_t}
          E_{P_0}\!\left[\varphi\!\left(
             \pi(U_t^{\xi R,R^{\mathsf T}\theta})\right)\right] \\
      &=\sup_{\theta\in\mathcal A_t}
          E_{P_0}\!\left[\varphi\!\left(
             \pi(U_t^{\xi,\theta})\right)\right] \\
      &=\mathcal T_t\varphi(\xi).
\end{align*}

Finally, if $\xi,\eta\in O_x(M)$, there is a unique $R\in O(d)$ such that
$\eta=\xi R$.  Hence $\mathcal T_t\varphi$ is constant on $O_x(M)$, proving
that \eqref{eq:manifold-semigroup} is independent of the chosen frame.
\end{proof}

\begin{proposition}
\label{prop:controlled-dpp}
Let \((V_t)_{t\geq0}\) be the value operators defined in
\eqref{eq:manifold-semigroup}. Then
\[
    V_t\bigl(C(M)\bigr)\subset C(M),
    \qquad t\geq0,
\]
and
\begin{equation}\label{eq:controlled-dpp}
    V_{t+s}\varphi
    =
    V_t\bigl(V_s\varphi\bigr),
    \qquad
    \varphi\in C(M),\quad s,t\geq0.
\end{equation}
Moreover, \(V_0=\operatorname{Id}\), and each \(V_t\) is monotone,
constant preserving, positively homogeneous, and subadditive.
Consequently, \((V_t)_{t\geq0}\) is a sublinear Markov semigroup on
\(C(M)\).

The conjugate lower operators
\[
    \underline V_t\varphi:=-V_t(-\varphi)
\]
satisfy
\begin{equation}\label{eq:lower-controlled-dpp}
    \underline V_{t+s}
    =
    \underline V_t\circ\underline V_s,
    \qquad s,t\geq0.
\end{equation}
\end{proposition}

\begin{proof}
We first work on the orthonormal frame bundle. 
For
\(\xi\in O(M)\), by \eqref{eq:frame-value} and 
Proposition~\ref{prop:frame-independence}, we have
\begin{equation}\label{eq:frame-base-value}
    \mathcal T_t\varphi(\xi)
    =
    V_t\varphi(\pi(\xi)).
\end{equation}

Because \(O(M)\) is compact, the horizontal vector fields are smooth
and bounded. Moreover, the admissible controls are uniformly bounded,
since
\[
    \theta_r\theta_r^{\mathsf T}\in\Sigma
\]
and \(\Sigma\) is compact. Standard stability estimates for the
controlled horizontal equation therefore imply that, for each fixed
\(t\geq0\),
\[
    \sup_{\theta\in\mathcal A_t}
    \left|
    E_{P_0}\!\left[
        \varphi\!\left(\pi(U_t^{\xi,\theta})\right)
    \right]
    -
    E_{P_0}\!\left[
        \varphi\!\left(\pi(U_t^{\eta,\theta})\right)
    \right]
    \right|
    \longrightarrow0
\]
as \(d_{O(M)}(\xi,\eta)\to0\). Hence
\(\mathcal T_t\varphi\in C(O(M))\). Since it is constant on each fibre,
it follows that
\[
    V_t\varphi\in C(M).
\]

We next prove the dynamic programming identity. The cases \(s=0\)
or \(t=0\) follow from \(V_0=\operatorname{Id}\). Fix \(s,t>0\),
\(x\in M\), and \(\xi\in O_x(M)\). Let
\(\theta\in\mathcal A_{t+s}\). Denote by
\(\theta^{t,\omega}\in\mathcal A_s\) the shifted continuation control
after time \(t\), acting on the shifted Brownian increments
\[
    W_{t+r}-W_t,
    \qquad 0\leq r\leq s.
\]
Strong uniqueness of the controlled horizontal equation gives the
flow property
\[
    U_{t+s}^{\xi,\theta}
    =
    U_s^{\,U_t^{\xi,\theta},\,\theta^{t,\omega}},
\]
where the equation on the right is driven by the Brownian increments
after time \(t\).

Conditioning on \(\mathcal F_t^0\), we obtain
\[
\begin{aligned}
    E_{P_0}\!\left[
        \varphi\!\left(\pi(U_{t+s}^{\xi,\theta})\right)
        \,\middle|\,\mathcal F_t^0
    \right]
    &\leq
    \mathcal T_s\varphi\!\left(U_t^{\xi,\theta}\right)\\
    &=
    V_s\varphi\!\left(\pi(U_t^{\xi,\theta})\right),
\end{aligned}
\]
where the last equality follows from
\eqref{eq:frame-base-value}. Taking expectations and then the
supremum over \(\theta\in\mathcal A_{t+s}\) yields
\begin{equation}\label{eq:dpp-upper}
    V_{t+s}\varphi(x)
    \leq
    V_t\bigl(V_s\varphi\bigr)(x).
\end{equation}

For the reverse inequality, fix \(\varepsilon>0\). Choose
\(\theta^0\in\mathcal A_t\) such that
\[
    E_{P_0}\!\left[
        V_s\varphi\!\left(\pi(U_t^{\xi,\theta^0})\right)
    \right]
    \geq
    V_t\bigl(V_s\varphi\bigr)(x)-\varepsilon.
\]

For \(\zeta\in O(M)\) and \(\theta\in\mathcal A_s\), write
\[
    J_s(\zeta,\theta)
    :=
    E_{P_0}\!\left[
        \varphi\!\left(\pi(U_s^{\zeta,\theta})\right)
    \right].
\]
For each \(\zeta\in O(M)\), choose an
\(\varepsilon\)-optimal control
\(\theta_\zeta\in\mathcal A_s\) such that
\[
    J_s(\zeta,\theta_\zeta)
    \geq
    \mathcal T_s\varphi(\zeta)-\varepsilon.
\]
The stability estimate above implies that there is a
\(\delta>0\) such that
\[
 \sup_{\theta\in\mathcal A_s}
 \bigl|J_s(\zeta,\theta)-J_s(\zeta',\theta)\bigr|
 <\frac{\varepsilon}{2}
 \quad\text{whenever }
 d_{O(M)}(\zeta,\zeta')<\delta.
\]
Taking suprema over controls also gives
\[
 \bigl|\mathcal T_s\varphi(\zeta)
       -\mathcal T_s\varphi(\zeta')\bigr|
 <\frac{\varepsilon}{2}
 \quad\text{whenever }
 d_{O(M)}(\zeta,\zeta')<\delta.
\]
By compactness, choose frames
\(\zeta_1,\ldots,\zeta_N\) whose \(\delta\)-balls cover
\(O(M)\), and a finite Borel partition
\(O(M)=A_1\cup\cdots\cup A_N\) with
\(A_k\subset B(\zeta_k,\delta)\).
Set \(\theta^k:=\theta_{\zeta_k}\). Then, for
\(\zeta\in A_k\),
\[
\begin{aligned}
 J_s(\zeta,\theta^k)
 &\geq J_s(\zeta_k,\theta^k)-\frac{\varepsilon}{2}\\
 &\geq \mathcal T_s\varphi(\zeta_k)
          -\frac{3\varepsilon}{2}\\
 &\geq \mathcal T_s\varphi(\zeta)-2\varepsilon.
\end{aligned}
\]
At time \(t\), let
\[
    E_k:=\{U_t^{\xi,\theta^0}\in A_k\}.
\]
On \(E_k\), use \(\theta^k\) as the continuation control,
driven by the Brownian increments after time \(t\).
Pasting this continuation control with \(\theta^0\) produces an
admissible control
\[
    \bar\theta\in\mathcal A_{t+s}.
\]
Using the flow property and conditioning at time \(t\), with
\(\theta^k\) driven by the Brownian increments after \(t\), we obtain
\[
\begin{aligned}
&E_{P_0}\!\left[
    \varphi\!\left(\pi(U_{t+s}^{\xi,\bar\theta})\right)
    \,\middle|\,\mathcal F_t^0
 \right] \\
&\quad=
 \sum_{k=1}^N I_{E_k}\,
 J_s\!\left(U_t^{\xi,\theta^0},\theta^k\right) \\
&\quad\geq
 \sum_{k=1}^N I_{E_k}
 \left[
    \mathcal T_s\varphi\!\left(U_t^{\xi,\theta^0}\right)
    -2\varepsilon
 \right] \\
&\quad=
 \mathcal T_s\varphi\!\left(U_t^{\xi,\theta^0}\right)
 -2\varepsilon.
\end{aligned}
\]
The inequality uses \(U_t^{\xi,\theta^0}\in A_k\) on \(E_k\).
Taking expectations and using \eqref{eq:frame-base-value} gives
\[
\begin{aligned}
 E_{P_0}\!\left[
    \varphi\!\left(\pi(U_{t+s}^{\xi,\bar\theta})\right)
 \right]
 &\geq
 E_{P_0}\!\left[
    \mathcal T_s\varphi\!\left(U_t^{\xi,\theta^0}\right)
 \right]-2\varepsilon \\
 &=
 E_{P_0}\!\left[
    V_s\varphi\!\left(\pi(U_t^{\xi,\theta^0})\right)
 \right]-2\varepsilon \\
 &\geq
 V_t\bigl(V_s\varphi\bigr)(x)-3\varepsilon.
\end{aligned}
\]
Taking the supremum over controls in \(\mathcal A_{t+s}\) and letting
\(\varepsilon\downarrow0\) gives
\[
    V_{t+s}\varphi(x)
    \geq
    V_t\bigl(V_s\varphi\bigr)(x).
\]
Together with \eqref{eq:dpp-upper}, this proves
\eqref{eq:controlled-dpp}. Monotonicity, preservation of constants and
sublinearity of \(V_t\) follow because \(V_t\varphi(x)\) is the
supremum over admissible controls of ordinary expectations of
\(\varphi(X_t^{\xi,\theta})\), with \(\xi\in O_x(M)\).

Finally,
\[
\begin{aligned}
    \underline V_{t+s}\varphi
    &=
    -V_{t+s}(-\varphi)\\
    &=
    -V_t\bigl(V_s(-\varphi)\bigr)\\
    &=
    -V_t\bigl(-\underline V_s\varphi\bigr)\\
    &=
    \underline V_t\bigl(\underline V_s\varphi\bigr),
\end{aligned}
\]
which proves \eqref{eq:lower-controlled-dpp}.
\end{proof}

The following result gives the control representation of the intrinsic \(G\)-semigroup.

\begin{proposition}
\label{prop:control-representation}
Let \(t>0\), \(x\in M\), and \(\varphi\in C(M)\). Then, for every
\(\xi\in O_x(M)\),
\begin{equation}\label{eq:control-representation}
    T_t\varphi(x)
    =
    \mathbb E^G\!\left[\varphi(X_t^x)\right]
    =
    V_t\varphi(x)
    =
    \sup_{\theta\in\mathcal A_t}
    E_{P_0}\!\left[
        \varphi\!\left(\pi(U_t^{\xi,\theta})\right)
    \right].
\end{equation}
The right-hand side is independent of the choice of
\(\xi\in O_x(M)\).

Moreover, the conjugate lower semigroup satisfies
\begin{equation}\label{eq:lower-control-representation}
    \underline T_t\varphi(x)
    :=
    -T_t(-\varphi)(x)
    =
    \inf_{\theta\in\mathcal A_t}
    E_{P_0}\!\left[
        \varphi\!\left(\pi(U_t^{\xi,\theta})\right)
    \right].
\end{equation}
\end{proposition}

\begin{proof}
We first prove the result for
\(\varphi\in\operatorname{Lip}(M)\). Define
\[
    \widehat V(t,\xi)
    :=
    \mathcal T_t\varphi(\xi)
    =
    \sup_{\theta\in\mathcal A_t}
    E_{P_0}\!\left[
        \varphi\!\left(\pi(U_t^{\xi,\theta})\right)
    \right].
\]
By Proposition~\ref{prop:frame-independence}, there is a well-defined
function \(v:[0,\infty)\times M\to\mathbb R\) such that
\[
    \widehat V(t,\xi)=v(t,\pi(\xi)),
    \qquad
    v(t,x)=V_t\varphi(x).
\]

By Proposition~\ref{prop:controlled-dpp} and the viscosity
characterization of controlled diffusion value functions
\cite[Section~V.3]{FlemingSoner2006}, \(\widehat V\) is a viscosity
solution on \(O(M)\) of
\begin{equation}\label{eq:frame-bellman}
    \partial_t\widehat V
    =
    \frac12
    \sup_{Q\in\Sigma}
    \sum_{a,b=1}^d
    Q_{ab}H_aH_b\widehat V,
    \qquad
    \widehat V(0,\xi)=\varphi(\pi(\xi)).
\end{equation}

Let \(\varepsilon_1,\ldots,\varepsilon_d\) be the standard basis of
\(\mathbb R^d\), and write
\(\xi=(x,e_1,\ldots,e_d)\), so that \(e_a=\xi\varepsilon_a\).
For \(f\in C^2(M)\), define, for sufficiently small \(s\),
\[
    \gamma_a(s):=\exp_x(se_a),
    \qquad
    e_i^{(a)}(s):=P^{\gamma_a}_{0,s}e_i,
\]
where \(P^{\gamma_a}_{0,s}\) is parallel transport along
\(\gamma_a\). The curve
\[
    \xi_a(s)
    :=
    \bigl(\gamma_a(s),
          e_1^{(a)}(s),\ldots,e_d^{(a)}(s)\bigr)
\]
is the horizontal lift of \(\gamma_a\) starting at \(\xi\);
in particular, \(\dot\xi_a(0)=H_a(\xi)\). Since
\[
    H_b(f\circ\pi)(\xi_a(s))
    =
    df_{\gamma_a(s)}\bigl(e_b^{(a)}(s)\bigr),
\]
we obtain
\begin{align}
    H_aH_b(f\circ\pi)(\xi)
    &=
    \left.\frac{d}{ds}\right|_{s=0}
    df_{\exp_x(se_a)}
       \bigl(P^{\gamma_a}_{0,s}e_b\bigr)
       \notag\\
    &=
    \operatorname{Hess}_x f(e_a,e_b)
    \label{eq:horizontal-hessian}\\
    &=
    \operatorname{Hess}_{\pi(\xi)}f
       \bigl(\xi\varepsilon_a,\xi\varepsilon_b\bigr).
       \notag
\end{align}
Here the second equality uses the fact that
\(e_b^{(a)}(s)\) is parallel along \(\gamma_a\);
see also the proof of Theorem~14 in
\cite{GengQianYang2014}.

To transfer \eqref{eq:frame-bellman} to \(M\), let
\(\psi\in C^{1,2}((0,\infty)\times M)\) touch \(v\) from above or
below at \((t_0,x_0)\), and choose \(\xi_0\in O_{x_0}(M)\). Then
\[
    (t,\xi)\longmapsto\psi(t,\pi(\xi))
\]
touches \(\widehat V\) from the corresponding side at
\((t_0,\xi_0)\). Using \eqref{eq:horizontal-hessian} in the viscosity
inequalities shows that \(v\) is a viscosity solution of
\[
    \partial_t v
    =
    \frac12\sup_{Q\in\Sigma}
    \sum_{a,b=1}^d
    Q_{ab}\,
    \operatorname{Hess}v
    \bigl(\xi\varepsilon_a,\xi\varepsilon_b\bigr)
    =
    G(\operatorname{Hess}v),
\]
with
\[
    v(0,x)=\varphi(x).
\]
The expression is independent of \(\xi\in O_x(M)\) by the
orthogonal invariance of \(G\), namely~\eqref{eq:G-orthogonal}.

On the other hand, from Theorem 14 in \cite{GengQianYang2014}, we know that 
\[
    u(t,x):=
    \mathbb E^G\!\left[\varphi(X_t^x)\right]
\]
is a viscosity solution of
\[
    \partial_tu=G(\operatorname{Hess}u),
    \qquad
    u(0,\cdot)=\varphi.
\]
Comparison and uniqueness therefore imply
\[
    v(t,x)=u(t,x),
\]
which proves \eqref{eq:control-representation} for Lipschitz
\(\varphi\).

For a general \(\varphi\in C(M)\), choose
\(\varphi_n\in\operatorname{Lip}(M)\) such that
\[
    \|\varphi_n-\varphi\|_\infty\longrightarrow0.
\]
Both the intrinsic \(G\)-semigroup and the controlled value operator
are contractions in the supremum norm. Passing to the limit proves
\eqref{eq:control-representation} for every \(\varphi\in C(M)\).

Finally,
\[
\begin{aligned}
    \underline T_t\varphi(x)
    &=
    -T_t(-\varphi)(x)\\
    &=
    -\sup_{\theta\in\mathcal A_t}
      E_{P_0}\!\left[
          -\varphi\!\left(\pi(U_t^{\xi,\theta})\right)
      \right]\\
    &=
    \inf_{\theta\in\mathcal A_t}
      E_{P_0}\!\left[
          \varphi\!\left(\pi(U_t^{\xi,\theta})\right)
      \right],
\end{aligned}
\]
which proves \eqref{eq:lower-control-representation}.
\end{proof}
Recall that a subset \(A\) of a standard Borel space \(E\) is called
\emph{analytic} if there exist a Polish space \(Y\) and a Borel set
\(B\subset E\times Y\) such that
\[
    A=\operatorname{proj}_E(B).
\]
A function \(f:E\to[-\infty,\infty]\) is called
\emph{upper semianalytic} if
\[
    \{x\in E:f(x)>c\}
\]
is analytic for every \(c\in\mathbb R\). 

Denote by \(\mathcal B(E)^P\) the \(P\)-completion of the Borel
\(\sigma\)-algebra. The universal \(\sigma\)-algebra is
\[
    \mathcal B^u(E)
    :=
    \bigcap_{P\in\mathbb P(E)}
    \mathcal B(E)^P,
\]
where \(\mathbb P(E)\) denotes the collection of all probability
measures on \(E\).
A set \(A\subset E\) is called \emph{universally measurable} if
\(A\in\mathcal B^u(E)\). A function \(f:E\to\mathbb R\) is universally
measurable if it is measurable from
\((E,\mathcal B^u(E))\) to \((\mathbb R,\mathcal B(\mathbb R))\).

Every Borel function is upper semianalytic, and every
upper semianalytic function is universally measurable.

The reason this class arises naturally in the control problem is that
taking the supremum over an uncountable family of controls may destroy
Borel measurability. Suppose that
\[
    V(x)
    :=
    \sup_{\theta\in\mathcal A(x)}J(x,\theta),
\]
where \(\mathcal A(x)\) denotes the set of admissible controls starting
from \(x\). Then, for every \(c\in\mathbb R\),
\[
\begin{aligned}
    \{x\in E:V(x)>c\}
    &=
    \left\{
        x\in E:
        \text{there exists }\theta\in\mathcal A(x)
        \text{ such that }J(x,\theta)>c
    \right\}\\
    &=
    \operatorname{proj}_E
    \left\{
        (x,\theta):
        \theta\in\mathcal A(x),\
        J(x,\theta)>c
    \right\}.
\end{aligned}
\]
If the set
\[
    \left\{
        (x,\theta):
        \theta\in\mathcal A(x),\
        J(x,\theta)>c
    \right\}
\]
is analytic, then its projection onto \(E\) is also analytic.
Consequently,
\[
    \{x\in E:V(x)>c\}
\]
is analytic for every \(c\in\mathbb R\). Hence \(V\) is upper
semianalytic, even when \(V\) cannot be shown to be Borel measurable.

{%
\begin{lemma}
\label{lem:control-representatives}
Fix \(T>0\), and put
\[
 K:=\{A\in\mathbb R^{d\times d}:AA^{\mathsf T}\in\Sigma\}.
\]
Equip \(\mathcal A_T\) with the \(L^2(ds\,dP_0)\) topology.
There is a map
\[
 \mathfrak r_T:\mathcal A_T\times[0,T]\times\Omega^0
 \longrightarrow K
\]
measurable with respect to the Borel \(\sigma\)-algebra of
\(\mathcal A_T\) and the raw Brownian predictable \(\sigma\)-algebra,
such that \(\mathfrak r_T(a,\cdot,\cdot)\) represents the control
class \(a\) for every \(a\in\mathcal A_T\).
\end{lemma}

\begin{proof}
The predictable \(L^2\)-space on canonical Wiener space is
separable, and its subset \(\mathcal A_T\) of \(K\)-valued classes
is closed. Choose a countable dense sequence \((a^m)_{m\geq1}\)
in \(\mathcal A_T\) and raw predictable, everywhere \(K\)-valued
representatives \(k^m\). Such representatives exist because the
usual augmentation changes predictable processes only up to
\(ds\,dP_0\)-null sets. For each \(j\geq1\), choose the first
index \(m_j(a)\) for which
\[
 \|a-a^{m_j(a)}\|_{L^2(ds\,dP_0)}<2^{-2j}.
\]
The choice \(a\mapsto m_j(a)\) is Borel. Moreover, for every \(a\),
\[
 \sum_{j\geq1}
 \|k^{m_{j+1}(a)}-k^{m_j(a)}\|_{L^1(ds\,dP_0)}
 \leq
 \sqrt T\sum_{j\geq1}
 \bigl(2^{-2(j+1)}+2^{-2j}\bigr)<\infty.
\]
Thus \(k^{m_j(a)}\) converges \(ds\,dP_0\)-almost everywhere for
each \(a\), and its limit represents \(a\). Define
\(\mathfrak r_T\) to be this limit where it exists and a fixed
element of \(K\) elsewhere. Closedness of \(K\) and the Borel
choice of the indices give the asserted values and joint
measurability.
\end{proof}
}

{%
\begin{proposition}
\label{prop:controlled-dpp-measurable}
For every bounded upper semianalytic function
\(\varphi:M\to\mathbb R\) and \(t>0\), define
\[
    V_t\varphi(x)
    :=
    \sup_{\theta\in\mathcal A_t}
    E_{P_0}\!\left[
        \varphi\bigl(\pi(U_t^{\xi,\theta})\bigr)
    \right],
    \qquad \xi\in O_x(M),
\]
and set \(V_0\varphi=\varphi\). This value is independent of
the chosen frame \(\xi\), and
{\((t,x)\mapsto V_t\varphi(x)\)
is bounded and upper semianalytic on \([0,\infty)\times M\).}
Moreover,
\begin{equation}\label{eq:controlled-dpp-measurable}
    V_{t+s}\varphi
    =
    V_t\bigl(V_s\varphi\bigr),
    \qquad s,t\geq0.
\end{equation}
{%
For \(t>0\), let \(\rho\) be a stopping rule on
\(C([0,t],M)\), with respect to its coordinate filtration
and with values in \([0,t]\), and put
\(\rho^{\xi,\theta}:=\rho(X_{\cdot}^{\xi,\theta})\).
Then the stopped dynamic programming identity holds:
\begin{equation}\label{eq:controlled-stopped-dpp}
    V_t\varphi(x)
    =
    \sup_{\theta\in\mathcal A_t}
    E_{P_0}\!\left[
        V_{t-\rho^{\xi,\theta}}\varphi
        \bigl(X_{\rho^{\xi,\theta}}^{\xi,\theta}\bigr)
    \right],
    \qquad \xi\in O_x(M).
\end{equation}
}
\end{proposition}
\begin{proof}
For \(t>0\), set
\[
    K:=\{A\in\mathbb R^{d\times d}:AA^{\mathsf T}\in\Sigma\}.
\]
Since \(\Sigma\) is compact, \(K\) is compact. Let
\(\mathscr H_t\) be the Hilbert space of square-integrable
predictable \(\mathbb R^{d\times d}\)-valued processes on
\([0,t]\times\Omega^0\), identified up to
\(ds\,dP_0\)-null sets. Then
\[
    \mathcal A_t
    =
    \{\theta\in\mathscr H_t:
      \theta_s\in K\quad ds\,dP_0\text{-a.e.}\}
\]
is a closed subset of \(\mathscr H_t\), and hence is a
Polish space.

For bounded upper semianalytic \(\varphi:M\to\mathbb R\),
define
\[
    J_t(\xi,\theta)
    :=
    E_{P_0}\!\left[
      \varphi\bigl(\pi(U_t^{\xi,\theta})\bigr)
    \right],
    \qquad
    \mathcal T_t\varphi(\xi)
    :=
    \sup_{\theta\in\mathcal A_t}J_t(\xi,\theta).
\]
{%
Fix \(T>0\). In a smooth Euclidean embedding of \(O(M)\), extend the
horizontal fields to smooth, compactly supported vector fields in the
ambient space. The It\^o form of the horizontal equation has diffusion
coefficient \(\sum_a H_a(U_r)(\theta_r)_{ak}\) in the \(k\)-th Brownian
direction and drift
\(\frac12\sum_{a,b}(Q_r^\theta)_{ab}\,DH_b(U_r)H_a(U_r)\).
These coefficients are uniformly Lipschitz in the embedded frame and
in the control on \(K\), since the fields and their derivatives are
bounded and \(K\) is compact. The Burkholder--Davis--Gundy and Gronwall
inequalities therefore give
\[
 E_{P_0}\!\left[
   \sup_{0\leq r\leq T}|U_r^{\xi,\theta}-U_r^{\eta,\vartheta}|^2
 \right]
 \leq C_T\left(
    |\xi-\eta|^2+
    E_{P_0}\!\int_0^T|\theta_r-\vartheta_r|^2\,dr
 \right)
\]
for \(\xi,\eta\in O(M)\) and \(\theta,\vartheta\in\mathcal A_T\),
where the norms are Euclidean for the embedded frames and Frobenius
for the control matrices. Thus the path law
\(\mathsf P^T_{\xi,\theta}:=P_0\circ(U_{\cdot}^{\xi,\theta})^{-1}\)
on \(C([0,T],O(M))\) is continuous for weak convergence, and hence Borel,
in \((\xi,\theta)\in O(M)\times\mathcal A_T\).
For \(0\leq h\leq T\), write \(e_h(\omega)=\omega(h)\).
The law on \(M\) of the projected process at time \(h\) is the pushforward
\[
    (h,\xi,\theta)\longmapsto
    (\pi\circ e_h)_{\#}\mathsf P^T_{\xi,\theta}.
\]
This is a Borel kernel since \((h,\omega)\mapsto\pi(\omega(h))\) is
jointly continuous and the fixed-horizon path law is Borel.
Integrating \(\varphi\) against this kernel gives an upper semianalytic
payoff in \((h,\xi,\theta)\) by
\cite[Proposition~7.48]{BertsekasShreve1978}, applied to \(-\varphi\).
Every control on \([0,h]\) extends to \([0,T]\) by a fixed element of
\(K\), so the supremum over \(\mathcal A_T\) equals
\(\mathcal T_h\varphi(\xi)\). Its strict superlevel sets are analytic
by projection over \(\mathcal A_T\).
By Proposition~\ref{prop:frame-independence} and its frame-change argument
for this payoff, \(\mathcal T_h\varphi\) is constant on each fibre.
The strict superlevel sets of \((h,x)\mapsto V_h\varphi(x)\) are
therefore the images of those of \((h,\xi)\mapsto\mathcal T_h\varphi(\xi)\)
under the continuous map \((h,\xi)\mapsto(h,\pi(\xi))\).
Thus \(V_h\varphi(x)\) is jointly upper semianalytic on \([0,T]\times M\),
and hence on \([0,\infty)\times M\) by taking integer \(T\).}

We now prove \eqref{eq:controlled-dpp-measurable}; the cases
\(s=0\) or \(t=0\) follow from \(V_0=\operatorname{Id}\).
For the inequality ``\(\leq\)'', fix
\(\theta\in\mathcal A_{t+s}\). For \(P_0\)-almost every
Brownian path up to time \(t\), its shifted continuation is
an element of \(\mathcal A_s\). The flow property and
conditioning on \(\mathcal F_t^0\) therefore give
\[
    E_{P_0}\!\left[
       \varphi\bigl(\pi(U_{t+s}^{\xi,\theta})\bigr)
       \,\middle|\,\mathcal F_t^0
    \right]
    \leq
    \mathcal T_s\varphi(U_t^{\xi,\theta}).
\]
Taking expectations and the supremum over \(\theta\) proves
this inequality.

For the reverse inequality, fix \(\varepsilon>0\).
The analytic measurable-selection theorem
{\cite[Proposition~7.50]{BertsekasShreve1978}} gives a
universally measurable choice
\(u\mapsto\theta^{u,\varepsilon}\in\mathcal A_s\) such that
\[
    J_s(u,\theta^{u,\varepsilon})
    \geq
    \mathcal T_s\varphi(u)-\varepsilon,
    \qquad u\in O(M).
\]
{%
Choose \(\theta^0\in\mathcal A_t\) such that
\[
 E_{P_0}\!\left[V_s\varphi
 \bigl(\pi(U_t^{\xi,\theta^0})\bigr)\right]
 \geq V_t(V_s\varphi)(x)-\varepsilon.
\]
Use the representative \(\mathfrak r_t(\theta^0,\cdot,\cdot)\)
before time \(t\). Write
\(\omega^t(r):=W_{t+r}(\omega)-W_t(\omega)\). After time \(t\),
define the continuation by
\[
 \bar\theta_{t+r}(\omega)
 :=\mathfrak r_s\!\left(
    \theta^{U_t^{\xi,\theta^0}(\omega),\varepsilon},
    r,\omega^t\right),
 \qquad 0<r\leq s.
\]
The selected control class has an
\(\mathcal F_t^0\)-measurable version: universal measurability
is sufficient because \(\mathcal F_t^0\) is completed.
Lemma~\ref{lem:control-representatives} and the independence of
the Brownian increments after \(t\) show that the pasted
\(\bar\theta\) is predictable and belongs to
\(\mathcal A_{t+s}\). Conditional on \(\mathcal F_t^0\), the
flow property and the choice of continuation give
\[
 E_{P_0}\!\left[
  \varphi\bigl(\pi(U_{t+s}^{\xi,\bar\theta})\bigr)
  \mid\mathcal F_t^0\right]
 \geq
 \mathcal T_s\varphi(U_t^{\xi,\theta^0})-\varepsilon.
\]
Taking expectations and using the choice of \(\theta^0\) give
}
\[
    V_{t+s}\varphi(x)
    \geq
    V_t(V_s\varphi)(x)-2\varepsilon.
\]
Letting \(\varepsilon\downarrow0\) proves
\eqref{eq:controlled-dpp-measurable}.
{%
We next prove \eqref{eq:controlled-stopped-dpp}.
Fix \(t>0\) and a stopping rule \(\rho\) as in the statement.
{Fix \(\theta\in\mathcal A_t\), use its raw predictable
representative from Lemma~\ref{lem:control-representatives}, and put
\(\tau=\rho^{\xi,\theta}\). By the pseudo-Markov property for
controlled diffusions \cite[Theorem~2.2]{ClaisseTalayTan2016},
applied to the horizontal equation in It\^o form in a smooth
Euclidean embedding, the conditional law of the continuation given
\(\mathcal F_\tau^0\) is that of the equation restarted from
\(U_\tau^{\xi,\theta}\), with the stopped Brownian past fixed in the
control and the equation driven by fresh Wiener increments. To apply the restart identity to the bounded upper semianalytic function
\(\varphi\), fix the control \(\theta\) and let \(\nu\) be the law of
\(X_t^{\xi,\theta}\) under \(P_0\). Since \(\varphi\) is universally
measurable, there exist a bounded Borel function \(\varphi_\nu\) and a
Borel set \(N\subset M\) such that \(\nu(N)=0\) and
\(\varphi=\varphi_\nu\) on \(M\setminus N\).
Let \(K_\omega\) denote the terminal law of the process restarted at
\(\tau\) with the stopped Brownian past fixed at \(\omega\).
Applying the Borel restart identity to \(\mathbf{1}_N\) gives
\[
    K_\omega(N)
    =
    E_{P_0}\!\left[
        \mathbf{1}_N(X_t^{\xi,\theta})
        \,\middle|\,\mathcal F_\tau^0
    \right]\!(\omega)
    =0
    \qquad\text{for \(P_0\)-almost every \(\omega\).}
\]
Thus replacing \(\varphi_\nu\) by \(\varphi\) changes neither the
conditional expectation nor the integral against \(K_\omega\), for
almost every stopped past. The restart identity therefore holds for
\(\varphi\). This argument is made separately for each control; no
common Borel version is needed.
For \(P_0\)-almost every stopped past, the shifted control is
admissible on \([0,t-\tau]\). Its conditional payoff is therefore at
most \(V_{t-\tau}\varphi(X_\tau^{\xi,\theta})\), which gives the
inequality \(\leq\) in \eqref{eq:controlled-stopped-dpp}.}

For the reverse inequality, fix \(T=t\). The joint upper
semianalyticity established above permits analytic selection
{\cite[Proposition~7.50]{BertsekasShreve1978}}
of a universally measurable map
\((h,u)\mapsto\theta^{h,u,\varepsilon}\in\mathcal A_T\)
such that, for every \(h\in[0,T]\), its restriction to
\([0,h]\) is \(\varepsilon\)-optimal for
\(\mathcal T_h\varphi(u)\). Extending a control on
\([0,h]\) to \([0,T]\) does not change the value at time
\(h\).
{%
Given \(\theta^0\in\mathcal A_t\), put
\[
 \tau:=\rho^{\xi,\theta^0},\qquad
 h:=t-\tau,\qquad
 u:=U_\tau^{\xi,\theta^0},
\]
and let \(\omega^\tau(r):=W_{\tau+r}(\omega)-W_\tau(\omega)\).
Using Lemma~\ref{lem:control-representatives}, define
\[
 \bar\theta_r(\omega)
 :=
 \begin{cases}
  \mathfrak r_t(\theta^0,r,\omega),&r\leq\tau(\omega),\\
  \mathfrak r_t\!\left(
     \theta^{h(\omega),u(\omega),\varepsilon},
     r-\tau(\omega),\omega^\tau\right),
     &r>\tau(\omega).
 \end{cases}
\]
The selected \(\mathcal A_t\)-valued random variable has an
\(\mathcal F_\tau^0\)-measurable version, because the
selector is universally measurable and the filtration is
completed. A raw predictable function of the shifted Brownian
path, with a parameter known at \(\tau\), becomes predictable
after \(\tau\); this follows first for predictable rectangles
and then by a monotone-class argument. The strong Markov property
and the \(K\)-valued representatives show that
\(\bar\theta\in\mathcal A_t\). The two developments agree up to
\(\tau\) by pathwise uniqueness. Since \(\rho\) is a stopping
rule on the projected path, its value is unchanged by this
continuation. Applying the same conditional restart identity to
\(\bar\theta\) and using the choice of continuation give
\[
 E_{P_0}\!\left[
  \varphi\bigl(\pi(U_t^{\xi,\bar\theta})\bigr)
  \mid\mathcal F_\tau^0\right]
 \geq \mathcal T_h\varphi(u)-\varepsilon
 =V_h\varphi(\pi(u))-\varepsilon.
\]
Taking expectations and the supremum over \(\theta^0\) gives
}
\[
    V_t\varphi(x)
    \geq
    \sup_{\theta^0\in\mathcal A_t}
    E_{P_0}\!\left[
        V_{t-\rho^{\xi,\theta^0}}\varphi
        \bigl(X_{\rho^{\xi,\theta^0}}^{\xi,\theta^0}\bigr)
    \right]-\varepsilon.
\]
Letting \(\varepsilon\downarrow0\) proves the stopped identity.
}
\end{proof}

\begin{remark}[Extension to bounded Borel data]
\label{rem:measurable-extension}
Every bounded Borel function is upper semianalytic. Thus
Proposition~\ref{prop:controlled-dpp-measurable} applies to
\(\varphi\in B_b(M)\), and we define
\(T_t\varphi:=V_t\varphi\) on this class. This extension
agrees with the intrinsic \(G\)-semigroup on \(C(M)\) by
Proposition~\ref{prop:control-representation}.
\end{remark}
}

\section{Positive-time regularization}
\label{sec:analytic}

Positive-time regularisation is one of the consequences of
uniformly parabolic Krylov--Safonov theory and a key analytic input in
the proof of the main theorem.  

{%
We use the following local control-law setup. Let
\(U\subset\mathbb R^d\) be open, let \(A\) be a parameter set,
and let \(a_\beta:U\to\mathbb S(d)\) and
\(b_\beta:U\to\mathbb R^d\), \(\beta\in A\), be coefficient fields.
On a cylinder \(Q\subset(0,\infty)\times U\), let
\(\mathfrak P(s,x)\) be a nonempty family of laws of continuous
processes \(X\) starting at \(x\), for each \((s,x)\in Q\).
Under each law, up to exit from \(Q\), suppose that
\[
    dX_r^i=\frac12b_{\beta_r}^i(X_r)\,dr+dM_r^i,
    \qquad
    d\langle M^i,M^j\rangle_r
       =a_{\beta_r}^{ij}(X_r)\,dr,
\]
for progressively chosen \(\beta_r\in A\).

For a bounded universally measurable \(v:Q\to\mathbb R\),
the \emph{local stopped dynamic programming property} means that
for every parabolic cylinder \(C\Subset Q\), every
\((s,x)\in C\), and every common path-based stopping rule
\(\sigma\) bounded by the exit time of \((s-r,X_r)\) from \(C\),
\begin{equation}\label{eq:local-stopped-dpp}
    v(s,x)
    =\sup_{P\in\mathfrak P(s,x)}
       E^P\!\left[v(s-\sigma,X_\sigma)\right].
\end{equation}
The corresponding formal Bellman equation is
\begin{equation}\label{eq:local-bellman-equation}
    \partial_s v=F(x,Dv,D^2v),
\end{equation}
where
\[
    F(x,p,X)
    :=\frac12\sup_{\beta\in A}
      \left\{a_\beta^{ij}(x)X_{ij}+b_\beta^i(x)p_i\right\}.
\]
The regularity result below uses \eqref{eq:local-stopped-dpp};
it does not assume that \(v\) is continuous or satisfies the
formal equation in the viscosity sense.
}

\begin{proposition}
\label{prop:local-Bellman-regularisation}
{Let \(x_0\in U\) and \(R>0\) satisfy
\(\overline{B_{2R}(x_0)}\subset U\).}
Let $s_0>4R^2$, and set the parabolic cylinder
\begin{equation*}
 Q_{2R}(s_0,x_0)
 :=
 (s_0-4R^2,s_0+4R^2)\times B_{2R}(x_0).
\end{equation*}
{In the preceding setup with
\(Q=Q_{2R}(s_0,x_0)\), suppose that \(v\) satisfies
the local stopped dynamic programming property
\eqref{eq:local-stopped-dpp}.}
Assume that there are constants
$0<\lambda_0\leq\Lambda_0<\infty$ and $K<\infty$ such that
\begin{equation*}
 \lambda_0|\zeta|^2
 \leq
 a_\beta^{ij}(x)\zeta_i\zeta_j
 \leq
 \Lambda_0|\zeta|^2
\end{equation*}
and
\begin{equation*}
 |b_\beta(x)|\leq K
\end{equation*}
for every $x\in B_{2R}(x_0)$, $\beta\in A$, and
$\zeta\in\mathbb R^d$.

Then there are $\alpha\in(0,1)$ and $C<\infty$, depending only on
$d$, $\lambda_0$, $\Lambda_0$ and $KR$, such that
\begin{equation*}
 |v(s_0,x)-v(s_0,y)|
 \leq
 {C\sup_{Q_{2R}(s_0,x_0)}|v|}
 \left(\frac{|x-y|}{R}\right)^\alpha
\end{equation*}
for all $x,y\in B_R(x_0)$.
\end{proposition}
\begin{proof}
We divide the proof into three steps.

\medskip

\noindent\emph{Step 1: Parabolic rescaling.}
Define
\[
    w(r,z)
    :=
    v\bigl(s_0+R^2r,\;x_0+Rz\bigr).
\]
The change of variables
\[
    {
    r=\frac{s-s_0}{R^2},
    \qquad
    z=\frac{x-x_0}{R}}
\]
maps the cylinder \(Q_{2R}(s_0,x_0)\) onto the fixed cylinder
\[
    \widehat Q_2:=(-4,4)\times B_2(0),
\]
and maps the time slice
$
    \{s_0\}\times B_R(x_0)
$
onto
$
    \{0\}\times B_1(0).
$

{%
Under this parabolic scaling the stopped identity
\eqref{eq:local-stopped-dpp} is preserved. The corresponding
rescaled processes have covariance and drift coefficients
\(\widetilde a_\beta\) and \(\widetilde b_\beta/2\),
respectively, with associated Bellman operator
}
\[
    \widetilde F(z,p,X)
    :=
    \frac12\sup_{\beta\in A}
    \left\{
        \widetilde a_\beta^{ij}(z)X_{ij}
        +
        \widetilde b_\beta^i(z)p_i
    \right\},
\]
with
\[
    \widetilde a_\beta^{ij}(z)
    :=
    a_\beta^{ij}(x_0+Rz),
    \qquad
    \widetilde b_\beta^i(z)
    :=
    R\,b_\beta^i(x_0+Rz).
\]

The ellipticity constants are unchanged:
\[
    \lambda_0|\zeta|^2
    \leq
    \widetilde a_\beta^{ij}(z)\zeta_i\zeta_j
    \leq
    \Lambda_0|\zeta|^2.
\]
Moreover,
\[
    |\widetilde b_\beta(z)|
    \leq KR.
\]
{Thus the rescaled stopped value problem has
structural constants depending only on
\(d,\lambda_0,\Lambda_0\) and \(KR\).}

\medskip
{%
\noindent\emph{Step 2. The interior estimate on a backward cylinder.}
To use the positive-time convention of \cite[Lemma~6.1]{ZhaoZhaoHarris2026},
write \(w_+(s,y):=w(s-5,y)\) on \(D:=(1,9)\times B_2(0)\).
For \(z\in B_1(0)\) set \(r=1/8\) and use the backward cylinders
\[
 C_a^-(5,z):=(5-a^2,5]\times B_a(z).
\]
Since \(4r=1/2\), the closure of \(C_{4r}^-(5,z)\) lies in \(D\).
The translated function \(w_+\) is bounded and universally measurable.
For each starting point the rescaled family of laws is nonempty.
Up to exit from the outer cylinder, every law has covariance between
\(\lambda_0 I_d\) and \(\Lambda_0 I_d\) and drift bounded by \(KR/2\).
The rescaled identity \eqref{eq:local-stopped-dpp} applies on its
subcylinders. In particular, the first hit of a compact set stopped
at cylinder exit, as used in the proof of the cited lemma, is a common
path-based stopping rule.

If \(z'\in B_1(0)\) and \(|z-z'|<r\), both \((5,z)\) and \((5,z')\)
belong to \(C_r^-(5,z)\), which includes its terminal time.
Their parabolic distance is \(|z-z'|\). The H\"older estimate
\cite[Lemma~6.1, equation~(6.2)]{ZhaoZhaoHarris2026} therefore gives
\[
 |w(0,z)-w(0,z')|
 \leq C_1\operatorname{osc}_{C_{4r}^-(5,z)}(w_+)
             \left(\frac{|z-z'|}{r}\right)^\alpha .
\]
The constants depend only on \(d,\lambda_0,\Lambda_0\) and \(KR\),
since \(r\) and the ratio of the cylinder radii are fixed.
The oscillation on the right is at most \(2\sup_{\widehat Q_2}|w|\).
For \(|z-z'|\geq r\), the direct bound
\(|w(0,z)-w(0,z')|\leq 2\sup_{\widehat Q_2}|w|\) suffices because
\((|z-z'|/r)^\alpha\geq1\). Absorbing the fixed factor \(r^{-\alpha}\)
into the constant gives
\begin{equation}\label{eq:normalized-Bellman-holder}
 |w(0,z)-w(0,z')|
 \leq C\sup_{\widehat Q_2}|w|\,|z-z'|^\alpha,
 \qquad z,z'\in B_1(0).
\end{equation}
}

\medskip

\noindent\emph{Step 3: Return to the original variables.}
Let \(x,y\in B_R(x_0)\), and set
\[
    z:=\frac{x-x_0}{R},
    \qquad
    z':=\frac{y-x_0}{R}.
\]
Then \(z,z'\in B_1(0)\) and
\[
    |z-z'|=\frac{|x-y|}{R}.
\]
Furthermore,
\[
    w(0,z)=v(s_0,x),
    \qquad
    w(0,z')=v(s_0,y),
\]
and
\[
    {\sup_{\widehat Q_2}|w|
    =
    \sup_{Q_{2R}(s_0,x_0)}|v|.}
\]
Therefore,
\[
    |v(s_0,x)-v(s_0,y)|
    \leq
    C\,
    {\sup_{Q_{2R}(s_0,x_0)}|v|}
    \left(\frac{|x-y|}{R}\right)^\alpha.
\]
{This proves the estimate directly for the
pointwise-defined value function, including bounded Borel
terminal data.}
\end{proof}

{In a chart \(\kappa_j\), take \(\mathfrak P(s,z)\) to be the laws
of \(\kappa_j(\pi(U^{\xi,\theta}))\) up to chart exit, with
\(\pi(\xi)=\kappa_j^{-1}(z)\) and \(\theta\in\mathcal A_s\).
Frame invariance makes this family independent of the initial frame.
A hitting or exit rule in a coordinate cylinder is a stopping rule
for the projected path on \(M\). Proposition~\ref{prop:controlled-dpp-measurable}
therefore gives \eqref{eq:local-stopped-dpp} for this family.}

\begin{lemma}
\label{lem:positive-time-regularisation}
There exists \(\alpha\in(0,1)\) such that, for every \(\tau>0\),
there is a constant \(C_\tau<\infty\) satisfying
\begin{equation*}
    \|T_t\varphi\|_{C^\alpha(M)}
    \leq
    C_\tau\|\varphi\|_\infty,
    \qquad
    t\geq\tau,\quad \varphi\in B_b(M).
\end{equation*}
In particular,
\[
    T_t\varphi\in C(M),
    \qquad
    t>0,\quad\varphi\in B_b(M).
\]
\end{lemma}
\begin{proof}
{\medskip\noindent\emph{Step 1: Boundedness and stopped dynamic programming.}}
Fix \(\varphi\in B_b(M)\) and define
\[
    u(s,x):=T_s\varphi(x),
    \qquad s\geq0,\quad x\in M.
\]
By monotonicity and preservation of constants,
\[
    -\|\varphi\|_\infty
    \leq
    u(s,x)
    \leq
    \|\varphi\|_\infty,
\]
and hence
\begin{equation*}
    \|u(s,\cdot)\|_\infty
    \leq
    \|\varphi\|_\infty,
    \qquad s\geq0.
\end{equation*}

{By Proposition~\ref{prop:controlled-dpp-measurable},
\(u\) is jointly upper semianalytic in time and space and
satisfies the stopped identity \eqref{eq:controlled-stopped-dpp}.
We verify below that its coordinate processes satisfy the
ellipticity bounds of Proposition~\ref{prop:local-Bellman-regularisation}.
That proposition then applies directly to \(u\), without an
intermediate viscosity-envelope argument.}

{\medskip\noindent\emph{Step 2: Coordinate characteristics and uniform ellipticity.}}
Choose finitely many coordinate neighborhoods
$\mathcal O_j'\Subset\mathcal O_j,
    j=1,\ldots,N$,
such that
$
    M=\bigcup_{j=1}^N\mathcal O_j'.
$
Let $    \kappa_j:\mathcal O_j\longrightarrow
    \Omega_j\subset\mathbb R^d
$
be the corresponding coordinate maps. On each \(\mathcal O_j\), choose a smooth local orthonormal frame
$(e_{j,1},\ldots,e_{j,d})$.
Writing \(z=(z^1,\ldots,z^d)\) for the coordinates on
\(\Omega_j\), we have
\[
    e_{j,a}\bigl(\kappa_j^{-1}(z)\bigr)
    =
    \sum_{i=1}^d
    e_{j,a}^{\,i}(z)
    \left.
        \frac{\partial}{\partial z^i}
    \right|_{\kappa_j^{-1}(z)},
    \ 
    z\in\Omega_j,\quad a=1,\ldots,d.
\]
Here \(e_{j,a}^{\,i}(z)\) denotes the \(i\)-th coordinate component of
the vector \(e_{j,a}\) at the point \(x=\kappa_j^{-1}(z)\).

Let \(\Gamma_{j,i\ell}^{\,k}\) denote the Christoffel symbols of the
Levi--Civita connection in the \(j\)-th chart, so that
\[
    \nabla_{\partial_i}\partial_\ell
    =
    \Gamma_{j,i\ell}^{\,k}\partial_k.
\]
For \(f\in C^\infty(M)\), let
\[
    \widehat f_j
    :=
    f\circ\kappa_j^{-1}
\]
denote its coordinate representation. If
\(x=\kappa_j^{-1}(z)\), then
\[
    \operatorname{Hess}_x f(\partial_i,\partial_\ell)
    =
    D_{i\ell}\widehat f_j(z)
    -
    \Gamma_{j,i\ell}^{\,k}(z)
    D_k\widehat f_j(z).
\]
Consequently,
\begin{equation*}
    \operatorname{Hess}_x f(e_{j,a},e_{j,b})
    =
    e_{j,a}^{\,i}(z)e_{j,b}^{\,\ell}(z)
    \left(
        D_{i\ell}\widehat f_j(z)
        -
        \Gamma_{j,i\ell}^{\,k}(z)
        D_k\widehat f_j(z)
    \right).
\end{equation*}

Define the coordinate representation of \(u\) by
\[
    u_j(s,z)
    :=
    u\bigl(s,\kappa_j^{-1}(z)\bigr),
    \qquad z\in\Omega_j.
\]
{The local controlled characteristics give the
following associated Bellman equation (used only after the
positive-time regularity is established):}
\[
    \partial_su_j
    =
    F_j\bigl(z,Du_j,D^2u_j\bigr),
\]
where
\[
    F_j(z,p,X)
    :=
    \frac12\sup_{Q\in\Sigma}
    \left\{
        a_{j,Q}^{\,i\ell}(z)X_{i\ell}
        +
        b_{j,Q}^{\,k}(z)p_k
    \right\},
\]
with
\begin{equation*}
    a_{j,Q}^{\,i\ell}(z)
    :=
    Q^{ab}e_{j,a}^{\,i}(z)e_{j,b}^{\,\ell}(z),
    \qquad
    b_{j,Q}^{\,k}(z)
    :=
    -a_{j,Q}^{\,i\ell}(z)
      \Gamma_{j,i\ell}^{\,k}(z).
\end{equation*}
{Indeed, if the moving frame is expressed relative
to the chosen local frame by an adapted orthogonal matrix
\(R_s\), then its covariance becomes
\(R_sQ_s^\theta R_s^{\mathsf T}\in\Sigma\) by orthogonal
invariance. Thus the local drift and covariance take the
displayed form, for an adapted \(Q_s\in\Sigma\).
The stopped identity \eqref{eq:controlled-stopped-dpp}
descends to each coordinate cylinder whose closure lies in
the chart, so \(u_j\) has the stopped dynamic programming
property required in
Proposition~\ref{prop:local-Bellman-regularisation}.}

{%
\medskip\noindent\emph{Step 3. Uniform chart bounds and distance comparison.}
Choose open sets \(\mathcal O_j''\) with
\(\mathcal O_j'\Subset\mathcal O_j''\Subset\mathcal O_j\).
The frame matrices and their inverses, the Christoffel symbols and
\(d\kappa_j\) are bounded on \(\overline{\mathcal O_j''}\).
By Assumption~\ref{ass:G} and finiteness of the cover there are common
constants \(\lambda_0,\Lambda_0>0\) and \(K<\infty\) such that
\[
 \lambda_0 I_d\leq a_{j,Q}(z)\leq\Lambda_0 I_d,
 \qquad |b_{j,Q}(z)|\leq K,
 \qquad z\in\kappa_j(\mathcal O_j''),\quad Q\in\Sigma .
\]
Compact containment in each coordinate image gives a single \(R_0>0\)
such that \(\overline{B_{2R_0}(\kappa_j(x))}\subset
\kappa_j(\mathcal O_j'')\) for every \(x\in\mathcal O_j'\).

Choose \(\delta_{\mathrm{ch}}>0\) smaller than the distance from
\(\overline{\mathcal O_j'}\) to \(M\setminus\mathcal O_j''\) for every
\(j\). If \(x,y\in\mathcal O_j'\) and \(d_g(x,y)<\delta_{\mathrm{ch}}\),
a minimizing geodesic from \(x\) to \(y\) stays in \(\mathcal O_j''\),
since every point on it is within \(d_g(x,y)\) of \(x\). Integrating
\(d\kappa_j\) along this geodesic gives, with
\(L:=\max\{1,\max_j\sup_{\mathcal O_j''}\|d\kappa_j\|_{\mathrm{op}}\}\),
\begin{equation}\label{eq:coordinate-distance-comparison}
 |\kappa_j(x)-\kappa_j(y)|\leq L\,d_g(x,y).
\end{equation}

\medskip\noindent\emph{Step 4. A common exponent and the global estimate.}
Fix \(\tau>0\) and put \(R_\tau=\min\{R_0,\sqrt{\tau/8}\}\).
For \(t\geq\tau\), the cylinder of Proposition~\ref{prop:local-Bellman-regularisation}
centred at \((t,\kappa_j(x))\) has lower time endpoint
\(t-4R_\tau^2\geq\tau/2\). Its rescaled drift is bounded by
\(KR_\tau/2\leq KR_0/2\). Applying that proposition with the fixed
bound \(KR_0\) on the rescaled coefficient \(\widetilde b\) gives the
same exponent \(\alpha\in(0,1)\) and constant \(C_0\) for all \(j\)
and \(\tau\).

Let \(\delta_{\mathrm{Leb}}>0\) be a Lebesgue number for
\(\{\mathcal O_j'\}\), and put
\(\delta_\tau=\min\{\delta_{\mathrm{Leb}},\delta_{\mathrm{ch}},R_\tau/L\}\).
If \(d_g(x,y)<\delta_\tau\), the two points lie in a common
\(\mathcal O_j'\), and \eqref{eq:coordinate-distance-comparison} puts
\(\kappa_j(y)\) in \(B_{R_\tau}(\kappa_j(x))\). The local estimate gives
\[
 |T_t\varphi(x)-T_t\varphi(y)|
 \leq C_0(L/R_\tau)^\alpha\|\varphi\|_\infty\,d_g(x,y)^\alpha .
\]
For \(d_g(x,y)\geq\delta_\tau\), the bound
\(2\|\varphi\|_\infty\) gives the same inequality with
\(2\delta_\tau^{-\alpha}\) in place of \(C_0(L/R_\tau)^\alpha\).
Taking the H\"older seminorm with respect to \(d_g\) and using
\(\|T_t\varphi\|_\infty\leq\|\varphi\|_\infty\) proves the lemma with
\[
 C_\tau=1+\max\{C_0(L/R_\tau)^\alpha,\,2\delta_\tau^{-\alpha}\}.
\]
}
The same estimate holds for \(V_tg\) whenever \(g:M\to\mathbb R\)
is bounded and upper semianalytic. Indeed, Proposition \ref{prop:controlled-dpp-measurable} gives
joint universal measurability of \((s,x)\mapsto V_sg(x)\) and the
stopped dynamic programming identity. Since the local coefficient
bounds are independent of \(g\), Proposition \ref{prop:local-Bellman-regularisation} applies as above.
\end{proof}

{%
\begin{corollary}[Positive-time factorisation]
\label{cor:positive-time-borel-extension}
For \(\varphi\in B_b(M)\) and \(t\geq r>0\),
\begin{equation}\label{eq:positive-step-factorisation}
 T_t\varphi=T_{t-r}(T_r\varphi),\qquad T_r\varphi\in C(M).
\end{equation}
\end{corollary}
\begin{proof}
Apply the semigroup identity \eqref{eq:controlled-dpp-measurable}
and Lemma~\ref{lem:positive-time-regularisation} at time \(r\).
\end{proof}
}

\section{Global parabolic Harnack inequality and exponential convergence}

\subsection{Global parabolic Harnack inequality}
The global parabolic Harnack inequality is the second analytic ingredient from the uniform Krylov-Safonov theory to prove the contraction of the G-semigroup.
Define the dual operator
\begin{equation*}
 G_*(A):=-G(-A).
\end{equation*}
It satisfies the same ellipticity bounds.  Indeed, for $P\geq0$,
\begin{equation*}
 G_*(A+P)-G_*(A)=G(-A)-G(-A-P),
\end{equation*}
and \eqref{eq:G-uniform-elliptic}, applied at $-A-P$, gives
\begin{equation}\label{eq:Gstar-elliptic}
 \frac\lambda2\tr P
 \leq G_*(A+P)-G_*(A)
 \leq\frac\Lambda2\tr P.
\end{equation}

\begin{lemma}
\label{lem:global-parabolic-harnack}
Fix \(\tau>0\). There exists a constant
 $C_{\mathrm H}
    =
    C_{\mathrm H}(M,\lambda,\Lambda,\tau)
    \geq1 $
with the following property. Let \(I\subset\mathbb R\) be an open
interval containing \([\tau/2,2\tau]\), and let
\(z\in C(M\times I)\) be a nonnegative viscosity solution of
\begin{equation}\label{eq:upper-harnack-equation}
    \partial_tz
    =
    G(\operatorname{Hess}z)
    \qquad\text{on }M\times I.
\end{equation}
Then
\begin{equation*}
    \sup_{x\in M}z(\tau,x)
    \leq
    C_{\mathrm H}
    \inf_{x\in M}z(2\tau,x).
\end{equation*}
The same estimate, with the same constant \(C_{\mathrm H}\),
holds with \(G\) replaced by \(G_*\).
\end{lemma}

\begin{proof}
We first verify that the parabolic Harnack inequality of
\cite[Theorem~1.2]{KimLee2014} applies to
\eqref{eq:upper-harnack-equation}.

For \(x\in M\), let \(\operatorname{Sym}(T_xM)\) denote the vector
space of symmetric bilinear forms on \(T_xM\); that is,
\[
    \operatorname{Sym}(T_xM)
    :=
    \left\{
        S:T_xM\times T_xM\longrightarrow\mathbb R:
        \begin{array}{l}
            S\text{ is bilinear, and}\\
            S(v,w)=S(w,v)\text{ for all }v,w\in T_xM
        \end{array}
    \right\}.
\]
Choose \(S\in\operatorname{Sym}(T_xM)\) and a \(g\)-orthonormal frame
\[
    e=(e_1,\ldots,e_d)\in O_x(M).
\]
Define the matrix representation of \(S\) in this frame by
\[
    [S]_e
    :=
    \bigl(S(e_a,e_b)\bigr)_{a,b=1}^d
    \in\mathbb S(d),
\]
and set
\[
    F_x(S):=G([S]_e).
\]
This definition is independent of the choice of orthonormal frame.
Indeed, if \(\widetilde e=eR\) for some \(R\in O(d)\), then
\[
    [S]_{\widetilde e}=R^{\mathsf T}[S]_eR.
\]
The orthogonal invariance of \(G\) therefore gives
\[
    G([S]_{\widetilde e})
    =
    G\bigl(R^{\mathsf T}[S]_eR\bigr)
    =
    G([S]_e).
\]

Let \(P\in\operatorname{Sym}(T_xM)\) be positive semidefinite.
Thus \(P(v,v)\geq0\) for every \(v\in T_xM\).
Its trace with respect to \(g\) is
\[
    \operatorname{tr}_g(P)
    :=
    \sum_{i,j=1}^d g^{ij}(x)P(\partial_i,\partial_j)
    =
    \sum_{a=1}^d P(e_a,e_a)
    =
    \operatorname{tr}([P]_e),
\]
where \((g^{ij}(x))\) is the inverse of
\((g_x(\partial_i,\partial_j))\), and
\(e=(e_1,\ldots,e_d)\) is \(g\)-orthonormal.
This definition is independent of the chosen orthonormal frame.
The uniform ellipticity of \(G\) then gives
\begin{equation*}
    \frac{\lambda}{2}\operatorname{tr}_g(P)
    \leq
    F_x(S+P)-F_x(S)
    \leq
    \frac{\Lambda}{2}\operatorname{tr}_g(P).
\end{equation*}
Thus, \(F\) is uniformly elliptic with ellipticity constants
\(\lambda/2\) and \(\Lambda/2\). Moreover,
\[
    F_x(0)=G(0)=0.
\]
Consequently, every viscosity solution of
\[
    \partial_tz=F(\operatorname{Hess}z)
\]
belongs to the Pucci viscosity class (see Definition 1.1 in \cite{KimLee2014})
\[
    S_P^*
    \left(
        \frac{\lambda}{2},
        \frac{\Lambda}{2},
        0
    \right).
\]

We next verify the intrinsic continuity of \(F\). Let \(x,y\in M\)
be sufficiently close that they are joined by a unique minimizing
geodesic, and let
\[
    L_{x,y}:T_xM\longrightarrow T_yM
\]
denote parallel transport along this geodesic. For
\(S\in\operatorname{Sym}(T_xM)\), define its parallel transport to
\(T_yM\) by
\[
    \mathcal P_{x\to y}S
    \in\operatorname{Sym}(T_yM),
\]
where
\[
    (\mathcal P_{x\to y}S)(v,w)
    :=
    S(L_{y,x}v,L_{y,x}w),
    \qquad v,w\in T_yM.
\]

If \(e=(e_1,\ldots,e_d)\) is an orthonormal frame at \(x\), then
\[
    L_{x,y}e
    :=
    (L_{x,y}e_1,\ldots,L_{x,y}e_d)
\]
is an orthonormal frame at \(y\). Moreover,
\[
    (\mathcal P_{x\to y}S)
    \bigl(L_{x,y}e_a,L_{x,y}e_b\bigr)
    =
    S(e_a,e_b),
\]
because \(L_{y,x}=L_{x,y}^{-1}\). Therefore
\[
    [\mathcal P_{x\to y}S]_{L_{x,y}e}
    =
    [S]_e.
\]
It follows that
\begin{equation*}
    F_y(\mathcal P_{x\to y}S)
    =
    F_x(S).
\end{equation*}
Thus \(F\) is intrinsically uniformly continuous with modulus of
continuity equal to zero.

Since \(M\) is compact, its sectional curvature is bounded below.
Choose \(\kappa_M\geq0\) such that
\[
    \operatorname{Sec}_M\geq-\kappa_M.
\]
Fix a Harnack radius \(r_{\mathrm H}>0\), depending only on \(M\),
sufficiently small. By
\cite[Theorem~1.2]{KimLee2014}, applied with zero right-hand side,
there exists \(C_{\mathrm{loc}}\geq1\), depending only on
$d,\lambda,\Lambda,\kappa_M,r_{\mathrm H}$,
such that, for every \(0<r\leq r_{\mathrm H}\),
\begin{equation}\label{eq:local-cylinder-harnack}
\begin{aligned}
    \sup_{B_r^g(p)\times(s-r^2,s]}z
    \leq
    C_{\mathrm{loc}}
    \inf_{B_r^g(p)\times(s+r^2,s+2r^2]}z,
\end{aligned}
\end{equation}
provided that
\[
    B_{2r}^g(p)\times(s-2r^2,s+2r^2]
    \subset M\times I.
\]
Here \(B_r^g(p)\) denotes the geodesic ball of radius \(r\) centred
at \(p\).

In particular, if
$d_g(p,q)<r$
and
$ [s-2r^2,s+2r^2]\subset I$, 
then \((p,s)\) belongs to the earlier cylinder in
\eqref{eq:local-cylinder-harnack}, while
\((q,s+2r^2)\) belongs to the later cylinder. Hence
\begin{equation}\label{eq:local-pointwise-harnack}
    z(s,p)
    \leq
    C_{\mathrm{loc}}z(s+2r^2,q).
\end{equation}

{%
The compactness and connectedness of $M$ allow the local estimate
\eqref{eq:local-pointwise-harnack} to be propagated between any two
points in a bounded number of steps. The uniform lower covariance
bound supplies ellipticity in every tangent direction at each step.
}
We now construct a global Harnack chain. Let
$D:=\operatorname{diam}_g(M)$.
Choose an integer \(N\geq2\), depending only on \(M\) and \(\tau\),
sufficiently large that, with
\begin{equation}\label{eq:harnack-chain-radius}
    r:=\sqrt{\frac{\tau}{2N}},
\end{equation}
we have
\begin{equation*}
    r\leq r_{\mathrm H},
    \qquad
    \frac{D}{N}<r.
\end{equation*}
Such an integer exists. Indeed, the first condition holds for all
sufficiently large \(N\), and the second condition is equivalent to
\(
    N>\frac{2D^2}{\tau}.
\)

Fix arbitrary \(x,y\in M\). Since \(M\) is compact and connected, it
is geodesically complete. Hence there exists a minimizing geodesic
joining \(x\) to \(y\). Parametrize the minimizing geodesic \(\gamma:[0,1]\to M\)
with constant speed and set
\[
    x_i:=\gamma(i/N),\qquad i=0,\ldots,N.
\]
Each subsegment is minimizing, so
\[
    d_g(x_{i-1},x_i)
    =\frac{d_g(x,y)}{N}
    \leq\frac{D}{N}<r.
\]

Divide the time interval \([\tau,2\tau]\) into \(N\) equal pieces by
setting
\[
    t_i
    :=
    \tau+\frac{i\tau}{N},
    \qquad i=0,\ldots,N.
\]
By \eqref{eq:harnack-chain-radius},
\(
    t_i-t_{i-1}
    =
    \frac{\tau}{N}
    =
    2r^2.
\)
Furthermore, since \(N\geq2\),
\(
    t_{i-1}-2r^2
    \geq
    \tau-\frac{\tau}{N}
    \geq
    \frac{\tau}{2},
\)
and
\(
    t_{i-1}+2r^2=t_i\leq2\tau.
\)
Thus, every time interval needed to apply
\eqref{eq:local-pointwise-harnack} is contained in \(I\).

Applying \eqref{eq:local-pointwise-harnack} successively gives
\[
\begin{aligned}
    z(\tau,x)
    =
    z(t_0,x_0)
    \leq
    C_{\mathrm{loc}}z(t_1,x_1)
    \leq
    C_{\mathrm{loc}}^2z(t_2,x_2)
    \leq \,\cdots
    \leq
    C_{\mathrm{loc}}^Nz(t_N,x_N)
    =
    C_{\mathrm{loc}}^Nz(2\tau,y).
\end{aligned}
\]
The integer \(N\) is independent of \(x\) and \(y\). Therefore, setting
$C_{\mathrm H}:=C_{\mathrm{loc}}^N$,
we obtain
\[
    z(\tau,x)
    \leq
    C_{\mathrm H}z(2\tau,y),
    \ \text{for\ any}\ x,y\in M.
\]
Taking the supremum over \(x\) and then the infimum over \(y\) gives
\[
    \sup_{x\in M}z(\tau,x)
    \leq
    C_{\mathrm H}
    \inf_{y\in M}z(2\tau,y).
\]

It remains to consider the dual operator
\[
    G_*(A):=-G(-A).
\]
By (\ref{eq:Gstar-elliptic}), \(G_*\) has the same ellipticity constants as \(G\). Moreover,
$G_*(0)=0$.
For every \(R\in O(d)\),
\[
\begin{aligned}
    G_*(R^{\mathsf T}AR)=
    -G(-R^{\mathsf T}AR)
    =
    -G\bigl(R^{\mathsf T}(-A)R\bigr)
    =
    -G(-A)    =
    G_*(A).
\end{aligned}
\]
Hence \(G_*\) is orthogonally invariant. The preceding local Harnack
estimate and the same chain argument therefore apply to
\[
    \partial_tz
    =
    G_*(\operatorname{Hess}z),
\]
which proves the second assertion.
\end{proof}

\begin{remark}
The assumptions that $M$ is connected and has no boundary are substantive.
On a disconnected manifold, different components retain different constants.
For a manifold with boundary, reflecting, Neumann or Dirichlet behaviour must
be specified, and the invariant object can change accordingly.
\end{remark}

\begin{remark}
\label{rem:role-dual-equation}
The contraction proof in Section~\ref{sec:main} applies
the Harnack inequality to both nonnegative shifts
\(T_t\varphi-\inf_M\varphi\) and
\(\sup_M\varphi-T_t\varphi\), governed at positive times by
\(G\) and \(G_*\), respectively. The two estimates control
opposite ends of the range of \(T_t\varphi\).
One can also obtain strict oscillation contraction from the
first Harnack inequality and the monotonicity of
\(t\mapsto\sup_M T_t\varphi\); the proof below uses both
equations to make the argument symmetric.
\end{remark}

\subsection{Exponential convergence and the invariant expectation}
\label{sec:main}

We begin with the geometric oscillation estimate.  It makes the rate and the
role of the dual equation transparent.

\begin{lemma}
\label{lem:strict-osc}
There exist $t_0>0$ and $\rho\in(0,1)$ such that
\begin{equation}\label{eq:strict-osc}
 \osc(T_{t_0}\varphi)
 \leq\rho\,\osc(\varphi),
 \qquad \varphi\in B_b(M).
\end{equation}
\end{lemma}

\begin{proof}
Let
\[
 u(t,x)=T_t\varphi(x),\qquad
 m=\inf_M\varphi,\qquad
 M_0=\sup_M\varphi,
\]
and put $R=M_0-m$. Comparison gives
\begin{equation*}
 m\leq u(t,x)\leq M_0.
\end{equation*}
We record explicitly that $u$ is a continuous viscosity solution at
every positive time.  Indeed, for every $s_0>0$,
Lemma~\ref{lem:positive-time-regularisation} gives
\[
 T_{s_0}\varphi\in C(M).
\]
By the semigroup property,
\[
 u(t,\cdot)
 =
 T_{t-s_0}\bigl(T_{s_0}\varphi\bigr),
 \qquad t\geq s_0.
\]
Since $T_{s_0}\varphi\in C(M)$, the viscosity-solution
identification \eqref{eq:manifold-PDE}, applied with initial datum
$T_{s_0}\varphi$, shows that
\[
 \partial_tu=G(\Hess u)
\]
on $M\times(s_0,\infty)$.  Since $s_0>0$ is arbitrary, $u$ is a
continuous viscosity solution of
\[
 \partial_tu=G(\Hess u)
\]
on $M\times(0,\infty)$.

Define
\[
 v(t,x)=u(t,x)-m,
 \qquad
 w(t,x)=M_0-u(t,x).
\]
Then $v,w\geq0$.  Translation invariance of the equation, together
with
\[
 G_*(A)=-G(-A),
\]
gives, in the viscosity sense,
\[
 \partial_tv=G(\Hess v),
 \qquad
 \partial_tw=G_*(\Hess w).
\]
Fix \(\tau>0\). Applying Lemma~\ref{lem:global-parabolic-harnack}
to \(v\) and \(w\) with the same constant \(C_{\mathrm H}\) gives
\begin{align}
 \sup_Mv(\tau,\cdot)&\leq {C_{\mathrm H}}\inf_Mv(2\tau,\cdot),
 \label{eq:H-v}\\
 \sup_Mw(\tau,\cdot)&\leq {C_{\mathrm H}}\inf_Mw(2\tau,\cdot).
 \label{eq:H-w}
\end{align}
Since $v(\tau,x)+w(\tau,x)=R$ for every $x$,
\[
 \max\{\sup_Mv(\tau,\cdot),\sup_Mw(\tau,\cdot)\}\geq R/2.
\]
If the first supremum is at least $R/2$, then \eqref{eq:H-v} implies
\[
 \inf_Mu(2\tau,\cdot)
 \geq m+\frac{R}{2{C_{\mathrm H}}}.
\]
If the second is at least $R/2$, then \eqref{eq:H-w} implies
\[
 \sup_Mu(2\tau,\cdot)
 \leq M_0-\frac{R}{2{C_{\mathrm H}}}.
\]
In either case,
\[
 \osc(T_{2\tau}\varphi)
 \leq\left(1-\frac1{2{C_{\mathrm H}}}\right)R.
\]
Take
\[
 t_0=2\tau,
 \qquad
 \rho=1-\frac1{2{C_{\mathrm H}}}\in(0,1).
\]
\end{proof}

\begin{theorem}
\label{thm:main}
Under Assumption~\ref{ass:G}, there exist constants $C\geq1$ and
$\gamma>0$ such that
\begin{equation}\label{eq:exp-osc}
 \osc(T_t\varphi)
 \leq
 Ce^{-\gamma t}\osc(\varphi),
 \qquad
 t\geq0,\quad \varphi\in B_b(M).
\end{equation}
For every $\varphi\in B_b(M)$ there exists a constant
$\Et_G[\varphi]$ such that
\begin{equation}\label{eq:uniform-convergence}
 \|T_t\varphi-\Et_G[\varphi]\|_\infty
 \leq
 Ce^{-\gamma t}\osc(\varphi),
 \qquad t\geq0.
\end{equation}
The functional
\[
 \Et_G:B_b(M)\longrightarrow\mathbb R
\]
is a sublinear expectation, is invariant under $(T_t)$, and is the
unique invariant sublinear expectation for $(T_t)$ on $B_b(M)$.
\end{theorem}

\begin{proof}
Let $t_0>0$ and $\rho\in(0,1)$ be the constants in
Lemma~\ref{lem:strict-osc}.  Iterating \eqref{eq:strict-osc} and
using the semigroup property gives
\begin{equation*}
 \osc(T_{nt_0}\varphi)
 \leq
 \rho^n\osc(\varphi),
 \qquad n\geq0.
\end{equation*}

For arbitrary $t\geq0$, write
\[
 t=nt_0+r,
 \qquad n\in \mathbb{N}_0,\quad 0\leq r<t_0.
\]
By the semigroup property and the oscillation nonexpansiveness
\eqref{eq:osc-nonexpansive},
\begin{align*}
 \osc(T_t\varphi)
 =
 \osc\bigl(T_rT_{nt_0}\varphi\bigr)
 \notag
 \leq
 \osc(T_{nt_0}\varphi)
 \notag
 \leq
 \rho^n\osc(\varphi).
\end{align*}
Set
\(
 \gamma:=-\frac{1}{t_0}\log\rho>0.
\)
Since $t<(n+1)t_0$, we have
 $nt_0>t-t_0$, and therefore
\begin{align*}
 \rho^n
 =
 e^{-\gamma nt_0}
 \notag
 \leq
 e^{\gamma t_0}e^{-\gamma t}
 =
 \rho^{-1}e^{-\gamma t}.
\end{align*}
Thus \eqref{eq:exp-osc} follows with, for example,
\(
 C:=\rho^{-1}.
\)

We next construct the limiting functional.  For
$\varphi\in B_b(M)$ define
\begin{equation*}
 a_\varphi(t)
 :=
 \inf_{x\in M}T_t\varphi(x),
 \qquad
 b_\varphi(t)
 :=
 \sup_{x\in M}T_t\varphi(x).
\end{equation*}
For every $s,t\geq0$, monotonicity and preservation of constants give
\[
 a_\varphi(t)
 \leq
 T_t\varphi
 \leq
 b_\varphi(t).
\]
Applying $T_s$ and using the semigroup property yields
\begin{equation*}
 a_\varphi(t)
 \leq
 T_{t+s}\varphi(x)
 \leq
 b_\varphi(t),
 \qquad x\in M.
\end{equation*}
Taking the infimum and supremum over $x$ gives
\begin{equation*}
 a_\varphi(t)
 \leq
 a_\varphi(t+s),
 \qquad
 b_\varphi(t+s)
 \leq
 b_\varphi(t).
\end{equation*}
Thus $a_\varphi$ is nondecreasing and $b_\varphi$ is nonincreasing.

Moreover,
\begin{equation*}
 \inf_M\varphi
 \leq
 a_\varphi(t)
 \leq
 b_\varphi(t)
 \leq
 \sup_M\varphi,
\end{equation*}
so both functions have finite limits as $t\to\infty$.  On the other
hand,
\begin{equation*}
 b_\varphi(t)-a_\varphi(t)
 =
 \osc(T_t\varphi)
 \leq
 Ce^{-\gamma t}\osc(\varphi)
 \longrightarrow0.
\end{equation*}
Hence the two limits coincide.  We define
\begin{equation*}
 \Et_G[\varphi]
 :=
 \lim_{t\to\infty}a_\varphi(t)
 =
 \lim_{t\to\infty}b_\varphi(t).
\end{equation*}

Since
\[
 a_\varphi(t)
 \leq
 T_t\varphi(x)
 \leq
 b_\varphi(t),
 \qquad x\in M,
\]
we also have
\begin{equation}\label{eq:pointwise-limit-E}
 \Et_G[\varphi]
 =
 \lim_{t\to\infty}T_t\varphi(x)
\end{equation}
for every $x\in M$, and the convergence is uniform in $x$.  More
precisely,
\begin{align*}
 |T_t\varphi(x)-\Et_G[\varphi]|
 &\leq
 b_\varphi(t)-a_\varphi(t)
 =
 \osc(T_t\varphi)
 \leq
 Ce^{-\gamma t}\osc(\varphi).
\end{align*}
Taking the supremum over $x\in M$ proves
\eqref{eq:uniform-convergence}.

We now verify that $\Et_G$ is a sublinear expectation.  For each
fixed $t\geq0$ and $x\in M$, the functional
\[
 \varphi\longmapsto T_t\varphi(x)
\]
is monotone, constant preserving, subadditive and positively
homogeneous.  Passing to the limit in
\eqref{eq:pointwise-limit-E} preserves these properties.  More
explicitly, if $\varphi\leq\psi$, then
\(
 T_t\varphi(x)\leq T_t\psi(x),
\)
and hence
\[
 \Et_G[\varphi]\leq\Et_G[\psi].
\]
For every constant $c$,
\(
 T_tc=c,
\)
so
\[
 \Et_G[c]=c.
\]
Furthermore,
\(
 T_t(\varphi+\psi)(x)
 \leq
 T_t\varphi(x)+T_t\psi(x),
\)
and therefore
\[
 \Et_G[\varphi+\psi]
 \leq
 \Et_G[\varphi]+\Et_G[\psi].
\]
Finally, for $c\geq0$,
\(
 T_t(c\varphi)(x)
 =
 c T_t\varphi(x),
\)
and hence
\[
 \Et_G[c\varphi]
 =
 c\Et_G[\varphi].
\]
Thus $\Et_G$ is a sublinear expectation on $B_b(M)$.

To prove invariance, let $s\geq0$.  By
\eqref{eq:pointwise-limit-E} and the semigroup property,
\begin{align*}
 \Et_G[T_s\varphi]
 &=
 \lim_{t\to\infty}T_t(T_s\varphi)(x)
 \notag=
 \lim_{t\to\infty}T_{t+s}\varphi(x)
 \notag=
 \Et_G[\varphi].
\end{align*}
Thus $\Et_G$ is invariant under $(T_t)$.

It remains to prove uniqueness.  Let $\mathcal E$ be any invariant
sublinear expectation for $(T_t)$ on $B_b(M)$.  Since a sublinear
expectation is $1$-Lipschitz in the supremum norm by
\eqref{eq:E-Lipschitz}, invariance and preservation of constants give
\begin{align*}
 |\mathcal E[\varphi]-\Et_G[\varphi]|
 =
 |\mathcal E[T_t\varphi]
   -\mathcal E[\Et_G[\varphi]]|
 \notag\leq
 \|T_t\varphi-\Et_G[\varphi]\|_\infty
 \notag\leq
 Ce^{-\gamma t}\osc(\varphi).
\end{align*}
Letting $t\to\infty$ gives
\[
 \mathcal E[\varphi]=\Et_G[\varphi],
 \qquad \varphi\in B_b(M).
\]
Hence $\Et_G$ is the unique invariant sublinear expectation for
$(T_t)$ on $B_b(M)$.
\end{proof}
\begin{remark}
\label{rem:continuous-observables}
For every \(\varphi\in B_b(M)\) and \(\delta>0\), positive-time
regularisation gives \(T_\delta\varphi\in C(M)\). By invariance,
\[
    \widetilde{\mathbb E}_G[\varphi]
    =
    \widetilde{\mathbb E}_G[T_\delta\varphi]
    =
    \left(
        \widetilde{\mathbb E}_G\big|_{C(M)}
    \right)[T_\delta\varphi].
\]
Thus the invariant expectation on \(B_b(M)\) is determined by its
restriction to \(C(M)\) through any positive time step.
\end{remark}
\begin{remark}
{Section~\ref{sec:analytic} uses the stopped dynamic programming
identity to regularise bounded Borel data at positive times. The exponential
convergence estimate in Theorem~\ref{thm:main} then follows from the
Harnack inequality and the semigroup property.}  It neither asserts nor requires that the individual controlled laws
possess densities.  In particular, the oscillation contraction
\eqref{eq:strict-osc} should not be described as a Doeblin minorisation.
\end{remark}

{%
\begin{lemma}
\label{lem:stationary-borel-cylinders}
On \(\widehat\Omega=C(\mathbb R;M)\), write
\(\widehat X_t(\omega)=\omega(t)\) and
\((\widehat\theta_s\omega)(t)=\omega(t+s)\).
The controlled operators \(V_h\) and the invariant expectation \(\Et_G\)
determine a stationary sublinear expectation \(\widehat{\mathbb E}\)
on bounded Borel cylinder functions, with one-time marginal \(\Et_G\).
It extends continuously to their completion \(\widehat{\mathcal D}\)
in the seminorm
\[
 \|F\|_2:=\bigl(\widehat{\mathbb E}[|F|^2]\bigr)^{1/2},
\]
where elements at zero distance are identified.
\end{lemma}

\begin{proof}
For bounded upper semianalytic \(g:M\to\mathbb R\),
the proof of Lemma~\ref{lem:positive-time-regularisation} gives
\(V_rg\in C(M)\) for every \(r>0\).
Define
\[
 \Et_G^{*}[g]:=\Et_G[V_r g].
\]
For \(s>r>0\), the semigroup identity gives
\(V_sg=T_{s-r}(V_rg)\), so invariance of \(\Et_G\) makes the
definition independent of \(r\). It agrees with \(\Et_G\) on
\(B_b(M)\) and satisfies \(\Et_G^{*}[V_hg]=\Et_G^{*}[g]\)
for every \(h\geq0\).

For the backward recursion, let \(P\) be a standard Borel parameter
space and \(f:P\times M\to\mathbb R\) bounded and upper semianalytic.
For each \(h>0\) the map
\[
 (p,x)\longmapsto V_h[f(p,\cdot)](x)
\]
is jointly upper semianalytic. Indeed, choose a Borel initial frame
over \(x\) using local frames on a finite Borel partition of \(M\).
Integrating \(f(p,\cdot)\) against the Borel terminal-law kernel of
Proposition~\ref{prop:controlled-dpp-measurable} gives an upper
semianalytic function of \((p,x,\theta)\). Taking the supremum
over the Polish control space preserves upper semianalyticity by
analytic projection.

Now let \(t_1<\cdots<t_n\) and
\(F=f(\widehat X_{t_1},\ldots,\widehat X_{t_n})\) with \(f\in B_b(M^n)\).
Set \(f_n=f\) and, for \(j=n-1,\ldots,1\), put
\[
 f_j(x_1,\ldots,x_j)
 :=
 V_{t_{j+1}-t_j}
    [f_{j+1}(x_1,\ldots,x_j,\cdot)](x_j).
\]
Each \(f_j\) is upper semianalytic by the parameterized assertion and
Borel diagonal evaluation. Define \(\widehat{\mathbb E}[F]=\Et_G^{*}[f_1]\).
Inserting an unused time between observations leaves the value unchanged
by the semigroup identity with the preceding observations fixed.
At the left endpoint this follows from invariance of \(\Et_G^{*}\),
and at the right endpoint from preservation of constants. Any two time
lists have a common refinement, and every tuple of observations at
distinct times is realized by a continuous path since \(M\) is path
connected. Hence the definition depends only on \(F\).
Monotonicity, preservation of constants, positive homogeneity and
subadditivity follow through the recursion from the corresponding
inequalities for the controlled suprema and \(\Et_G\).
Only time differences enter the recursion, so shifting all observation
times preserves the expectation.

On cylinders, sublinearity and Cauchy--Schwarz give
\( |\widehat{\mathbb E}[F]-\widehat{\mathbb E}[H]|
   \leq\widehat{\mathbb E}[|F-H|]\leq\|F-H\|_2\).
The expectation therefore extends to the completion, and the shifts
extend as isometries. Lipschitz truncations extend by continuity as
well. On elements taking values in \([0,1]\), multiplication extends
by \(|ab-cd|\leq |a-c|+|b-d|\) for \(a,b,c,d\in[0,1]\).
\end{proof}
}

\begin{corollary}
\label{thm:ergodic}
Under Assumption~\ref{ass:G}, every function
\(\varphi\in B_b(M)\) satisfying
\[
    T_t\varphi=\varphi,
    \qquad t\geq0,
\]
is constant.

{The stationary system of
Lemma~\ref{lem:stationary-borel-cylinders} is ergodic on
\(\widehat{\mathcal D}\). More precisely, an indicator element is an
element \(I\) of this completion with \(0\leq I\leq1\) and \(I^2=I\).
If \(I\circ\widehat\theta_t=I\) in \(\widehat{\mathcal D}\) for every
\(t\in\mathbb R\), then
\[
 \widehat{\mathbb E}[I]=0
 \quad\text{or}\quad
 \widehat{\mathbb E}[1-I]=0 .
\]
In particular this applies to each shift-invariant event whose
indicator is represented in the canonical domain.}
\end{corollary}

\begin{proof}
Let \(\varphi\in B_b(M)\) satisfy \(T_t\varphi=\varphi\) for every
\(t\geq0\). By Theorem~\ref{thm:main},
\[
    \|\varphi-\Et_G[\varphi]\|_\infty
    =
    \|T_t\varphi-\Et_G[\varphi]\|_\infty
    \longrightarrow0
    \qquad\text{as }t\to\infty.
\]
Hence \(\varphi\) is constant.

{We next verify stochastic continuity of the semigroup
and the canonical process.}
Let \(d\) denote the Riemannian distance on \(M\). Compactness of
\(O(M)\) and the uniform covariance bounds in
Assumption~\ref{ass:G} imply that the coefficients of the controlled
horizontal equation are uniformly bounded in a smooth Euclidean
embedding. The standard second-moment estimate therefore gives
\[
    \sup_{\xi\in O(M)}
    \sup_{\theta\in\mathcal A_h}
    E_{P_0}\!\left[
        d\!\left(
            X_h^{\xi,\theta},\pi(\xi)
        \right)^2
    \right]
    \leq Ch,
    \qquad 0<h\leq1,
\]
where \(C\) is independent of \(\xi\), \(\theta\), and \(h\).

{For the semigroup, for every
\(x\in M\), \(\delta>0\), and any frame \(\xi\in O_x(M)\),
the control representation and Markov's inequality give
\[
\begin{aligned}
 T_h I_{M\setminus B(x,\delta)}(x)
 &=\sup_{\theta\in\mathcal A_h}
   E_{P_0}\!\left[
     I_{\{d(X_h^{\xi,\theta},x)\geq\delta\}}
   \right]\\
 &\leq\frac{1}{\delta^2}
   \sup_{\theta\in\mathcal A_h}
   E_{P_0}\!\left[d(X_h^{\xi,\theta},x)^2\right]
 \leq\frac{Ch}{\delta^2}\longrightarrow0
 \qquad(h\downarrow0).
\end{aligned}
\]}

For \(0<h\leq1\), define
\[
    \psi_h(x)
    :=
    T_h\bigl(d(x,\cdot)^2\bigr)(x),
    \qquad x\in M.
\]
The uniform increment estimate gives
\[
    0\leq\psi_h(x)\leq Ch,
    \qquad x\in M.
\]

{For the canonical coordinate process \(\widehat X\),
the definition of the stationary expectation gives}
\[
    \widehat{\mathbb E}\!\left[
        d(\widehat X_{s+h},\widehat X_s)^2
    \right]
    =
    {\Et_G^{*}[\psi_h]}
    \leq Ch.
\]
Consequently, for every \(\delta>0\),
\[
    \widehat{\mathbb E}\!\left[
        I_{\{
            d(\widehat X_{s+h},\widehat X_s)>\delta
        \}}
    \right]
    \leq
    \frac{Ch}{\delta^2}
    \longrightarrow0
    \qquad\text{as }h\downarrow0.
\]
Stationarity gives the corresponding estimate for negative
increments. Thus the canonical process is stochastically
continuous.

{%
We prove the invariant-event conclusion directly. Let \(F,H\) be
cylinder functions with values in \([0,1]\). Denote the last observation
time of \(F\) by \(a\) and the first observation time of \(H\) by \(b\).
Apply the backward recursion of Lemma~\ref{lem:stationary-borel-cylinders}
to \(H\) down to time \(b\), and denote the resulting function by
\(k:M\to[0,1]\). Then \(k\) is upper semianalytic and
\(c:=\widehat{\mathbb E}[H]=\Et_G^{*}[k]\).
If \(s=t+b-a>0\), the first observation of
\(H\circ\widehat\theta_t\) occurs a time \(s\) after \(a\).
With the observations of \(F\) fixed, its value is a nonnegative scalar.
Positive homogeneity therefore reduces the future part of the product
recursion at time \(a\) to \(F\,(V_s k)(\widehat X_a)\).
Comparing this with \(cF\) in the remaining recursion gives
\[
 \left|\widehat{\mathbb E}[F(H\circ\widehat\theta_t)]
        -\widehat{\mathbb E}[F]\widehat{\mathbb E}[H]\right|
 \leq \|V_s k-c\|_\infty .
\]
For any fixed \(r>0\) and \(s>r\), we have
\(V_s k=T_{s-r}(V_r k)\), where \(V_r k\in C(M)\) and
\(\Et_G[V_r k]=c\). Theorem~\ref{thm:main} thus makes the right-hand
side tend to zero as \(t\to\infty\).

Let \(I\) be an invariant indicator element of \(\widehat{\mathcal D}\).
Choose cylinder functions \(F_n\) with \(\|F_n-I\|_2\to0\),
truncating them to \([0,1]\). Put \(H_n=1-F_n\).
Since \(I(1-I)=0\), shift invariance of \(I\) and the isometry of the
shifts give, uniformly in \(t\),
\[
 \|F_n(H_n\circ\widehat\theta_t)\|_2
 \leq \|F_n-I\|_2
     +\|(H_n-(1-I))\circ\widehat\theta_t\|_2
 =2\|F_n-I\|_2 .
\]
First let \(t\to\infty\) with \(n\) fixed in the cylinder product
estimate, and then let \(n\to\infty\). Continuity of the expectation
yields \(\widehat{\mathbb E}[I]\widehat{\mathbb E}[1-I]=0\),
as asserted.
}
\end{proof}

\section{Riemannian volume and the nonlinear correction}
\label{sec:volume}

\subsection{General volatility uncertainty}

Let
\[
    \mu:=\frac{\operatorname{vol}_g}{\operatorname{vol}_g(M)}
\]
be normalized Riemannian volume.
{%
For standard Brownian motion, \(G(A)=\frac12\tr A\) and
\(T_t\) is the heat semigroup generated by
\(\frac12\Delta_M\). On a connected compact manifold,
\(\mu\) is its unique invariant probability measure, and the
stationary Brownian motion is ergodic
\cite{Yosida1951}; see also \cite[Chapter~4]{Hsu2002}.
}
For intrinsic \(G\)-Brownian motion with general volatility
uncertainty, we shall see that
\[
    {%
    -\Et_G[-\varphi]
    \leq \int_M\varphi\,d\mu
    \leq \Et_G[\varphi],}
\]
while \(\mu\) need not be invariant under the nonlinear semigroup.
We quantify this failure of invariance by an explicit nonnegative
nonlinear correction.

\begin{lemma}
\label{lem:scalar-covariance}
Suppose that \(\Sigma\) satisfies Assumption \ref{ass:G}. There exists $q\in[\lambda,\Lambda]$ such that
\begin{equation*}
 qI_d\in\Sigma.
\end{equation*}
\end{lemma}

\begin{proof}
Choose $Q_0\in\Sigma$ and let $dR$ denote normalized Haar measure on
$O(d)$.  By convexity, compactness and orthogonal invariance of
$\Sigma$,
\[
 \overline Q
 :=
 \int_{O(d)}RQ_0R^{\mathsf T}\,dR
 \in\Sigma.
\]
For every $S\in O(d)$, invariance of Haar measure gives
\[
 S\overline Q S^{\mathsf T}
 =
 \int_{O(d)}SRQ_0R^{\mathsf T}S^{\mathsf T}\,dR
 =
 \overline Q.
\]
Hence $\overline Q$ commutes with every orthogonal matrix and
therefore
\(
 \overline Q=qI_d
\)
for some $q>0$.  Taking traces yields
\(
 q
 =
 \frac1d\tr Q_0.
\)
Since
\(
 \lambda I_d\leq Q_0\leq\Lambda I_d,
\)
we obtain
\(
 q\in[\lambda,\Lambda].
\)
Thus $qI_d\in\Sigma$.
\end{proof}

Fix from now on one such $q$ and define
\begin{equation}\label{eq:nonlinear-defect}
 \mathcal N_G(A)
 :=
 G(A)-\frac q2\tr A,
 \qquad A\in\mathbb S(d).
\end{equation}
Since \(qI_d\in\Sigma\), it is an admissible covariance matrix
in the supremum defining \(G\).  Consequently,
\begin{equation}\label{eq:defect-positive}
 \mathcal N_G(A)\geq0,
 \qquad A\in\mathbb S(d).
\end{equation}

The following regularity and generator fact will be used below.

\begin{lemma}
\label{lem:volume-regularity}
Let \(0<\alpha<1\), \(\varphi\in C^{2,\alpha}(M)\), and put
\[
    u(t,x):=T_t\varphi(x).
\]
Then:
\begin{enumerate}[label=\textup{(\roman*)}]
    \item
    For every \(0<\varepsilon<T<\infty\), there exists
    \(\beta\in(0,1)\) such that
    \[
        u\in C^{1+\beta/2,\,2+\beta}
        ([\varepsilon,T]\times M).
    \]
    In particular,
    \begin{equation}\label{eq:volume-classical-PDE}
        \partial_tu(t,x)=G(\Hess u(t,x)),
        \qquad t>0,\quad x\in M,
    \end{equation}
    holds pointwise.

    \item
    The nonlinear generator satisfies
    \begin{equation}\label{eq:generator-smooth}
        \lim_{t\downarrow0}
        \frac{T_t\varphi-\varphi}{t}
        =
        G(\Hess\varphi)
    \end{equation}
    uniformly on \(M\).
\end{enumerate}
\end{lemma}

\begin{proof}
By the semigroup/PDE identification in
\eqref{eq:manifold-PDE}, \(u\) is a continuous viscosity solution
with initial value \(\varphi\). Moreover, monotonicity and
preservation of constants imply
\[
    \|u(t,\cdot)\|_\infty\leq\|\varphi\|_\infty,
    \qquad t\geq0.
\]

\medskip
\noindent
(i) \emph{Positive-time classical regularity.}
{%
Write \(u_j(t,z)=u(t,\kappa_j^{-1}(z))\). By the chart calculation
in Lemma~\ref{lem:positive-time-regularisation}, \(u_j\) is a
viscosity solution of
\[
 \partial_t u_j=\sup_{Q\in\Sigma}L_{j,Q}u_j,
 \qquad
 L_{j,Q}f=\tfrac12 a_{j,Q}^{i\ell}\partial_{i\ell}f
              +\tfrac12 b_{j,Q}^k\partial_k f .
\]
Fix a ball \(B\Subset\Omega_j\) and \(0<t_0<t_1\).
On \(\overline B\) the matrices \(a_{j,Q}/2\) are uniformly elliptic.
The coefficients \(a_{j,Q},b_{j,Q}\) and their first two spatial
derivatives are bounded uniformly in \(Q\), since the frame coefficients
and Christoffel symbols are smooth and \(\Sigma\) is compact.
Thus the Bellman operator is convex in the Hessian and uniformly
Lipschitz in the gradient.

To use Krylov's backward equation, set \(S=t_1-t_0\) and
\(w(s,z)=-e^s u_j(t_1-s,z)\). Then
\[
 \partial_s w+\inf_{Q\in\Sigma}L_{j,Q}w-w=0
 \qquad\text{in }(0,S)\times B .
\]
The coefficient bounds above put this infimum of linear operators
in the Bellman class of \cite[Chapter~6, Section~1]{Krylov1987}.
Indeed, the term \(-w\) gives the strict signs required there
at the constants \(\pm K\) for any \(K>\|w\|_\infty\).
The ball satisfies the exterior sphere condition, and \(w\) is
continuous on the closed cylinder. With its lateral and terminal
values as boundary data, \cite[Theorem~6.4.3]{Krylov1987} gives
a classical solution of class \(C^{1+\beta/2,\,2+\beta}\) on
interior subcylinders for some \(\beta\in(0,1)\).
Parabolic comparison identifies this solution with \(w\).
See also \cite[Remark~3.3]{CrandallKocanLionsSwiech1999} for this use of
Krylov's theorem on domains satisfying an exterior sphere condition.
Undoing the change of variables gives the same interior regularity
for \(u_j\). A finite cover of \([\varepsilon,T]\times M\) by
such interior subcylinders gives the assertion with the smallest
of their exponents. The viscosity equation now holds pointwise,
which proves \eqref{eq:volume-classical-PDE}.
}

\medskip
\noindent
(ii) \emph{Uniform convergence of the generator.}
Set
\[
    h:=G(\Hess\varphi)\in C(M).
\]
For each \(\eta>0\), choose \(h_\eta\in C^\infty(M)\) such that
\[
    \|h_\eta-h\|_\infty\leq\eta,
\]
and define
\[
    K_\eta
    :=
    \max\left\{
        \|G(\Hess h_\eta)\|_\infty,\,
        \|G(-\Hess h_\eta)\|_\infty
    \right\}
    <\infty.
\]
By sublinearity of \(G\), pointwise on \(M\),
\[
\begin{aligned}
    -tG(-\Hess h_\eta)
    &\leq
    G\bigl(\Hess(\varphi+th_\eta)\bigr)-h\leq
    tG(\Hess h_\eta).
\end{aligned}
\]
Hence
\[
    \left|
        G\bigl(\Hess(\varphi+th_\eta)\bigr)-h
    \right|
    \leq K_\eta t.
\]

Consider the functions
\[
    w_\eta^\pm(t,x)
    :=
    \varphi(x)+th_\eta(x)
    \pm\eta t
    \pm\frac{K_\eta}{2}t^2.
\]
Since the last two terms are constant in space,
\[
    \Hess w_\eta^\pm
    =
    \Hess(\varphi+th_\eta).
\]
Therefore,
\[
\begin{aligned}
    \partial_tw_\eta^+
    -
    G(\Hess w_\eta^+)
    &\geq h_\eta-h+\eta
    \geq0,\\
    \partial_tw_\eta^-
    -
    G(\Hess w_\eta^-)
    &\leq h_\eta-h-\eta
    \leq0.
\end{aligned}
\]
{%
Thus \(w_\eta^+\) and \(w_\eta^-\) are classical
upper and lower barriers, respectively, for \(u(t,x)=T_t\varphi(x)\).
For each fixed \(t\), they have the same \(C^{2,\alpha}\) spatial
regularity as \(\varphi\), since their other terms are smooth in \(x\). At \(t=0\),
both coincide with \(u(0,\cdot)=\varphi\). The comparison principle
on any finite time interval therefore gives
\[
    w_\eta^-(t,x)
    \leq T_t\varphi(x)
    \leq w_\eta^+(t,x).
\]
}
Subtracting \(\varphi\), dividing by \(t>0\), and using
\(\|h_\eta-h\|_\infty\leq\eta\), we obtain
\[
    \left\|
        \frac{T_t\varphi-\varphi}{t}-h
    \right\|_\infty
    \leq
    2\eta+\frac{K_\eta}{2}t.
\]
Letting first \(t\downarrow0\) with \(\eta\) fixed, and then
\(\eta\downarrow0\), proves \eqref{eq:generator-smooth} uniformly
on \(M\).
\end{proof}

\begin{proposition}
\label{prop:volume-evolution}
Let \(0<\alpha<1\), \(\varphi\in C^{2,\alpha}(M)\), and put
\[
    u(t,x):=T_t\varphi(x).
\]
Then, for every \(t>0\),
\begin{equation}\label{eq:volume-derivative-general}
    \frac{d}{dt}\int_Mu(t,x)\,\mu(dx)
    =
    \int_M\mathcal N_G(\Hess u(t,x))\,\mu(dx)
    \geq0.
\end{equation}
Moreover,
\begin{equation}\label{eq:volume-representation-general}
    \Et_G[\varphi]
    =
    \int_M\varphi\,d\mu
    +
    \int_0^\infty\!\int_M
    \mathcal N_G(\Hess u(t,x))\,\mu(dx)\,dt,
\end{equation}
where the time integral is a finite nonnegative improper integral.

In particular,
\begin{equation}\label{eq:volume-bracket}
    -\Et_G[-\varphi]
    \leq
    \int_M\varphi\,d\mu
    \leq
    \Et_G[\varphi].
\end{equation}
{The inequalities in \eqref{eq:volume-bracket} also hold for every
\(\varphi\in B_b(M)\).}
\end{proposition}

\begin{proof}
By Lemma~\ref{lem:volume-regularity}, \(u\) belongs to
\(C^{1,2}([\varepsilon,T]\times M)\) for every
\(0<\varepsilon<T<\infty\), and satisfies
\eqref{eq:volume-classical-PDE} pointwise. Since \(M\) is compact,
we may differentiate under the integral to obtain
\begin{equation*}
    \frac{d}{dt}\int_Mu(t,x)\,\mu(dx)
    =
    \int_MG(\Hess u(t,x))\,\mu(dx),
    \qquad t>0.
\end{equation*}
Fix \(t>0\) and set \(Y:=\operatorname{grad}_g u(t,\cdot)\).
By the classical regularity of \(u\), \(Y\) is a \(C^1\) vector
field, and
\[
    \tr_g(\Hess u(t,\cdot))
    =
    \Delta_Mu(t,\cdot)
    =
    \operatorname{div}_gY.
\]
The divergence theorem gives
\[
    \int_M\operatorname{div}_gY\,d\operatorname{vol}_g
    =
    \int_{\partial M}g(Y,\nu)\,d\sigma_g
    =
    0,
\]
where \(\nu\) denotes the outward unit normal and
\(d\sigma_g\) the induced boundary measure. The boundary integral
vanishes because \(\partial M=\varnothing\).
Since \(\mu\) is normalized Riemannian volume, it follows that
\begin{equation*}
    \int_M\Delta_Mu(t,x)\,\mu(dx)
    =
    \frac{1}{\operatorname{vol}_g(M)}
    \int_M\operatorname{div}_gY\,d\operatorname{vol}_g
    =
    0.
\end{equation*}
Consequently,
\begin{align*}
    \frac{d}{dt}\int_Mu(t,x)\,\mu(dx)
    &=
    \int_M
    \left[
        G(\Hess u(t,x))
        -
        \frac q2\Delta_Mu(t,x)
    \right]\mu(dx)
    \notag\\
    &=
    \int_M
    \mathcal N_G(\Hess u(t,x))\,\mu(dx)
    \geq0,
\end{align*}
where the last inequality follows from
\eqref{eq:defect-positive}. This proves
\eqref{eq:volume-derivative-general}.

Integrating from \(\varepsilon\) to \(T\), where
\(0<\varepsilon<T\), yields
\begin{align}
    &\int_Mu(T,x)\,\mu(dx)
    -
    \int_Mu(\varepsilon,x)\,\mu(dx)
    \notag\\
    &\qquad=
    \int_\varepsilon^T\!\int_M
    \mathcal N_G(\Hess u(t,x))\,\mu(dx)\,dt.
    \label{eq:volume-finite-time-representation}
\end{align}
By Theorem~\ref{thm:main},
\[
    u(T,\cdot)=T_T\varphi
    \longrightarrow\Et_G[\varphi]
\]
uniformly as \(T\to\infty\). Since \(\mu(M)=1\),
\begin{equation}\label{eq:volume-limit-infinity}
    \lim_{T\to\infty}
    \int_Mu(T,x)\,\mu(dx)
    =
    \Et_G[\varphi].
\end{equation}
On the other hand, the uniform generator limit
\eqref{eq:generator-smooth} implies
\[
    \|T_\varepsilon\varphi-\varphi\|_\infty
    \longrightarrow0
    \qquad\text{as }\varepsilon\downarrow0.
\]
Therefore,
\begin{equation}\label{eq:volume-limit-zero}
    \lim_{\varepsilon\downarrow0}
    \int_Mu(\varepsilon,x)\,\mu(dx)
    =
    \int_M\varphi\,d\mu.
\end{equation}

To justify the improper integral, note that monotonicity and
preservation of constants give
\[
    \inf_M\varphi
    \leq u(t,x)\leq
    \sup_M\varphi,
    \qquad t\geq0,\quad x\in M.
\]
Together with
\eqref{eq:volume-finite-time-representation}, this yields
\[
    0
    \leq
    \int_\varepsilon^T\!\int_M
    \mathcal N_G(\Hess u(t,x))\,\mu(dx)\,dt
    \leq
    \operatorname{osc}(\varphi).
\]
The integrand is nonnegative, so these integrals increase as
\(T\) increases and \(\varepsilon\) decreases. Hence the
improper integral exists and is finite. Letting first
\(T\to\infty\) and then \(\varepsilon\downarrow0\) in
\eqref{eq:volume-finite-time-representation}, and using
\eqref{eq:volume-limit-infinity} and
\eqref{eq:volume-limit-zero}, proves
\eqref{eq:volume-representation-general}.

The nonnegativity of the correction term gives
\begin{equation*}
    \int_M\varphi\,d\mu
    \leq
    \Et_G[\varphi].
\end{equation*}
Applying this inequality to \(-\varphi\) gives
\[
    -\int_M\varphi\,d\mu
    \leq
    \Et_G[-\varphi],
\]
and hence
\[
    -\Et_G[-\varphi]
    \leq
    \int_M\varphi\,d\mu.
\]
Thus \eqref{eq:volume-bracket} holds for
\(\varphi\in C^{2,\alpha}(M)\).

{To extend the bracket to bounded Borel functions, let
\(P_t^{(q)}\) be the ordinary heat semigroup with generator
\(\frac q2\Delta_M\), where \(qI_d\in\Sigma\) is given by
Lemma~\ref{lem:scalar-covariance}. The constant admissible
volatility \(\theta_s=\sqrt q\,I_d\) has covariance
\(\theta_s\theta_s^{\mathsf T}=qI_d\). Using this volatility in the
control representation gives
\(P_t^{(q)}\varphi(x)\leq T_t\varphi(x)\) for every
\(\varphi\in B_b(M)\). Normalized Riemannian volume is
invariant for \(P_t^{(q)}\); this identity holds for bounded
Borel functions since equality of the corresponding finite
Borel measures on \(C(M)\) extends to \(B_b(M)\). Hence
\[
 \int_M\varphi\,d\mu
 =\int_M P_t^{(q)}\varphi\,d\mu
 \leq\int_M T_t\varphi\,d\mu
 \xrightarrow[t\to\infty]{}\Et_G[\varphi],
\]
where Theorem~\ref{thm:main} gives the last limit uniformly
on \(M\). Applying the same inequality to \(-\varphi\)
proves the other half of \eqref{eq:volume-bracket} for all
\(\varphi\in B_b(M)\).}
\end{proof}

\begin{remark}
The scalar $q$ supplied by Lemma~\ref{lem:scalar-covariance} need not
be unique.  However, the volume evolution identity is independent
of this choice.  Indeed, if $q_1I_d,q_2I_d\in\Sigma$, then
\[
 \int_M
 \left[
 \mathcal N_G^{(q_1)}(\Hess u)
 -
 \mathcal N_G^{(q_2)}(\Hess u)
 \right]d\mu
 =
 -\frac{q_1-q_2}{2}
 \int_M\Delta_Mu\,d\mu
 =
 0.
\]
\end{remark}

\begin{theorem}[{Covariance rigidity}]
\label{thm:volume-iff-linear}
{Under Assumption~\ref{ass:G}, the following statements are equivalent.}
\begin{enumerate}[label=\textup{(\roman*)}]
    \item
    \begin{equation*}
        \Et_G[\varphi]
        =
        \int_M\varphi\,d\mu
        \qquad
        \text{for every }\varphi\in C(M).
    \end{equation*}

    \item
    There exists \(q\in[\lambda,\Lambda]\) such that
    \begin{equation*}
        G(A)=\frac q2\tr A,
        \qquad A\in\mathbb S(d).
    \end{equation*}

    \item
    There exists \(q\in[\lambda,\Lambda]\) such that
    \begin{equation*}
        \Sigma=\{qI_d\}.
    \end{equation*}
    \item
    {The functional \(\Et_G\) is linear on \(C(M)\).}
\end{enumerate}
\end{theorem}

\begin{proof}
{Integration against \(\mu\) is linear, so \textup{(i)}
implies \textup{(iv)}. Conversely, if \textup{(iv)} holds, then for
every \(\varphi\in C(M)\) the volume bracket \eqref{eq:volume-bracket}
gives
\[
 \Et_G[\varphi]=-\Et_G[-\varphi]
 \leq \int_M\varphi\,d\mu \leq \Et_G[\varphi].
\]
Thus \textup{(iv)} implies \textup{(i)}.}

We next prove the equivalence of \textup{(ii)} and
\textup{(iii)}. If \(\Sigma=\{qI_d\}\), then the definition of
\(G\) immediately gives
\[
    G(A)=\frac12\tr(qI_dA)=\frac q2\tr A,
    \qquad A\in\mathbb S(d).
\]
Thus \textup{(iii)} implies \textup{(ii)}.

Conversely, suppose \textup{(ii)} holds. For every \(Q\in\Sigma\)
and every \(A\in\mathbb S(d)\),
\[
    \frac12\tr(QA)
    \leq
    G(A)
    =
    \frac q2\tr A.
\]
Hence
\begin{equation*}
    \tr\bigl((Q-qI_d)A\bigr)\leq0,
    \qquad A\in\mathbb S(d).
\end{equation*}
Taking \(A=Q-qI_d\) gives
\[
    \tr\bigl((Q-qI_d)^2\bigr)\leq0.
\]
Since \(Q-qI_d\) is symmetric,
\[
    \tr\bigl((Q-qI_d)^2\bigr)
    =
    \sum_{i,j=1}^d (Q-qI_d)_{ij}^{\,2}
    \geq0.
\]
Therefore \(Q=qI_d\). Since \(\Sigma\) is nonempty and
\(Q\in\Sigma\) was arbitrary, \(\Sigma=\{qI_d\}\).
This proves \textup{(ii)} implies \textup{(iii)}.

\medskip
We next prove that \textup{(ii)} implies \textup{(i)}.
Under \textup{(ii)}, equation \eqref{eq:manifold-PDE} becomes
\[
    \partial_tu=\frac q2\Delta_Mu.
\]
By uniqueness, \((T_t)\) coincides with the classical heat
semigroup with generator \(\frac q2\Delta_M\).

Let \(\varphi\in C(M)\). The classical heat flow is smooth for
positive times, so the divergence theorem gives
\[
    \frac{d}{dt}\int_MT_t\varphi\,d\mu
    =
    \frac q2\int_M\Delta_M(T_t\varphi)\,d\mu
    =
    0,
    \qquad t>0.
\]
Together with the uniform convergence
\(T_t\varphi\to\varphi\) as \(t\downarrow0\), this yields
\[
    \int_MT_t\varphi\,d\mu
    =
    \int_M\varphi\,d\mu,
    \qquad t\geq0.
\]
By Theorem~\ref{thm:main},
\(T_t\varphi\to\Et_G[\varphi]\) uniformly as \(t\to\infty\).
Since \(\mu(M)=1\), passing to the limit gives
\[
    \Et_G[\varphi]
    =
    \int_M\varphi\,d\mu.
\]
Thus \textup{(ii)} implies \textup{(i)}.

\medskip
Finally, assume \textup{(i)}. Let \(qI_d\in\Sigma\) be the
scalar covariance fixed after
Lemma~\ref{lem:scalar-covariance}, so that
\[
    \mathcal N_G(A)
    =
    G(A)-\frac q2\tr A
    \geq0,
    \qquad A\in\mathbb S(d).
\]
Suppose, to the contrary, that \textup{(ii)} fails. Then there
exists \(A_0\in\mathbb S(d)\) such that
\begin{equation}\label{eq:defect-strict-A0}
    \mathcal N_G(A_0)>0.
\end{equation}

Fix \(x_0\in M\) and an orthonormal frame
\(e=(e_1,\ldots,e_d)\) of \(T_{x_0}M\).
Choose normal coordinates
\[
    \kappa:\mathcal O\longrightarrow\kappa(\mathcal O)
    \subset\mathbb R^d
\]
associated with this frame, with \(\kappa(x_0)=0\).
Choose
\(\chi\in C_c^\infty(\kappa(\mathcal O))\) such that
\(\chi=1\) near \(0\), and define
\[
    \widehat\varphi(z)
    :=
    \frac12\chi(z)\,z^{\mathsf T}A_0z.
\]
Let \(\varphi=\widehat\varphi\circ\kappa\) on \(\mathcal O\)
and extend it by zero outside \(\mathcal O\). Then
\(\varphi\in C^\infty(M)\).
Since \(\chi=1\) near \(0\),
\(D_{ij}\widehat\varphi(0)=(A_0)_{ij}\).
The normal coordinates satisfy
\(\partial_i|_{x_0}=e_i\) and \(\Gamma^k_{ij}(0)=0\). 
{This vanishing holds at the centre \(x_0\) of the normal
coordinates; in general, the Christoffel symbols need not vanish
elsewhere on \(M\).}
Thus, the coordinate formula for the Hessian gives
\[
    \Hess_{x_0}\varphi(e_i,e_j)
    =
    D_{ij}\widehat\varphi(0)
    -
    \sum_{k=1}^d
    \Gamma^k_{ij}(0)D_k\widehat\varphi(0)
    =
    (A_0)_{ij}.
\]
Consequently,
\begin{equation*}
    [\Hess_{x_0}\varphi]_e=A_0.
\end{equation*}

By continuity and \eqref{eq:defect-strict-A0},
\(\mathcal N_G(\Hess\varphi)>0\) on a neighbourhood of
\(x_0\). It is nonnegative everywhere by
\eqref{eq:defect-positive}. Since every nonempty open set has
positive Riemannian volume,
\begin{equation*}
    \int_M\mathcal N_G(\Hess\varphi)\,d\mu>0.
\end{equation*}

{%
By the uniform generator limit \eqref{eq:generator-smooth},
the definition \eqref{eq:nonlinear-defect}, and
\(\int_M\Delta_M\varphi\,d\mu=0\), we obtain
\begin{equation}\label{eq:volume-right-derivative-positive}
    \left.\frac{d}{dt}\right|_{t=0+}
    \int_M T_t\varphi\,d\mu
    =
    \int_M\mathcal N_G(\Hess\varphi)\,d\mu
    >0,
\end{equation}
where the strict inequality was proved above.
}

On the other hand, \(T_t\varphi\in C(M)\) for every \(t\geq0\).
Thus \textup{(i)} and invariance of \(\Et_G\) imply
\begin{align*}
    \int_MT_t\varphi\,d\mu
    =
    \Et_G[T_t\varphi]
    =
    \Et_G[\varphi]
    =
    \int_M\varphi\,d\mu,
    \qquad t\geq0.
\end{align*}
This contradicts
\eqref{eq:volume-right-derivative-positive}.
Therefore \textup{(ii)} holds, completing the proof.
\end{proof}

\subsection{Scalar volatility uncertainty}

Consider the scalar covariance family
\begin{equation}\label{eq:scalar-Sigma}
    \Sigma
    =
    \{rI_d:
      \underline\sigma^2\leq r\leq\overline\sigma^2\},
    \qquad
    0<\underline\sigma\leq\overline\sigma.
\end{equation}
For every \(A\in\mathbb S(d)\),
\begin{align}
    G(A)
    &=
    \frac12
    \sup_{\underline\sigma^2\leq r\leq\overline\sigma^2}
    r\,\tr A
    \notag\\
    &=
    \frac12
    \left[
        \overline\sigma^2(\tr A)^+
        -
        \underline\sigma^2(\tr A)^-
    \right]
    \notag\\
    &=
    \frac{\underline\sigma^2}{2}\tr A
    +
    \frac{\overline\sigma^2-\underline\sigma^2}{2}
    (\tr A)^+.
    \label{eq:scalar-G}
\end{align}
Here \(a^\pm:=\max\{\pm a,0\}\).

Let \(0<\alpha<1\), \(\varphi\in C^{2,\alpha}(M)\), and set
\[
    u(t,x):=T_t\varphi(x).
\]
The manifold equation \eqref{eq:manifold-PDE} then takes the form
\begin{equation*}
    \partial_tu
    =
    \frac12
    \left[
        \overline\sigma^2(\Delta_Mu)^+
        -
        \underline\sigma^2(\Delta_Mu)^-
    \right].
\end{equation*}

For this scalar model, choose \(q=\underline\sigma^2\) in
\eqref{eq:nonlinear-defect}. By \eqref{eq:scalar-G},
\begin{equation*}
    \mathcal N_G(A)
    =
    G(A)-\frac{\underline\sigma^2}{2}\tr A
    =
    \frac{\overline\sigma^2-\underline\sigma^2}{2}
    (\tr A)^+.
\end{equation*}
Since \(\tr_g(\Hess u)=\Delta_Mu\), it follows that
\begin{equation*}
    \mathcal N_G(\Hess u)
    =
    \frac{\overline\sigma^2-\underline\sigma^2}{2}
    (\Delta_Mu)^+.
\end{equation*}

Proposition~\ref{prop:volume-evolution} therefore gives, for
every \(t>0\),
\begin{equation}\label{eq:scalar-mean-evolution}
    \frac{d}{dt}\int_Mu(t,x)\,\mu(dx)
    =
    \frac{\overline\sigma^2-\underline\sigma^2}{2}
    \int_M(\Delta_Mu(t,x))^+\,\mu(dx)
    \geq0,
\end{equation}
and
\begin{equation}\label{eq:scalar-limit-representation}
    \Et_G[\varphi]
    =
    \int_M\varphi\,d\mu
    +
    \int_0^\infty
    \left[
        \frac{\overline\sigma^2-\underline\sigma^2}{2}
        \int_M(\Delta_Mu(t,x))^+\,\mu(dx)
    \right]dt.
\end{equation}
The nonnegative correction term is finite.

Thus the Riemannian-volume mean is nondecreasing along the
nonlinear heat flow. If
\(\underline\sigma=\overline\sigma\), the equation reduces to
the classical heat equation with constant diffusivity, and
Theorem~\ref{thm:volume-iff-linear} gives
\[
    \Et_G[\varphi]=\int_M\varphi\,d\mu.
\]
Under strict volatility uncertainty, the following result gives
strict inequalities for every nonconstant function in
\(C^{2,\alpha}(M)\).

\begin{corollary}
\label{cor:strict-mean}
Assume that \(\Sigma\) is given by \eqref{eq:scalar-Sigma}, with
\[
    0<\underline\sigma<\overline\sigma.
\]
If \(0<\alpha<1\) and \(\varphi\in C^{2,\alpha}(M)\) is
nonconstant, then
\begin{equation}\label{eq:strict-bracket}
    -\Et_G[-\varphi]
    <
    \int_M\varphi\,d\mu
    <
    \Et_G[\varphi].
\end{equation}
\end{corollary}

\begin{proof}
Set
\[
    m(t):=\int_MT_t\varphi\,d\mu,
    \qquad t\geq0.
\]
Since \(M\) is connected and compact without boundary, every
harmonic function on \(M\) is constant. Thus nonconstancy of
\(\varphi\) implies
\begin{equation*}
    \Delta_M\varphi\not\equiv0.
\end{equation*}
The divergence theorem also gives
\begin{equation}\label{eq:laplacian-zero-mean-phi}
    \int_M\Delta_M\varphi\,d\mu=0.
\end{equation}
Since \(\Delta_M\varphi\) is continuous, these two facts imply
that its positive and negative parts both have positive
integrals. In particular,
\begin{equation*}
    \int_M(\Delta_M\varphi)^+\,d\mu>0.
\end{equation*}

By the uniform generator limit
\eqref{eq:generator-smooth},
\begin{align*}
    m'(0+)
    =
    \int_MG(\Hess\varphi)\,d\mu
    =
    \frac{\overline\sigma^2-\underline\sigma^2}{2}
    \int_M(\Delta_M\varphi)^+\,d\mu
    >0,
\end{align*}
where we used \eqref{eq:scalar-G} and
\eqref{eq:laplacian-zero-mean-phi}.
Consequently, there exists \(t_*>0\) such that
\[
    m(t_*)>m(0).
\]

We next show that \(m\) is nondecreasing by a direct semigroup
comparison. Let \(P_s^{(q)}\) be the classical heat semigroup
with generator \(\frac q2\Delta_M\), where
\(q=\underline\sigma^2\).
Since the constant covariance \(qI_d\) is admissible, the
control representation gives, pointwise on \(M\),
\[
    T_s\psi\geq P_s^{(q)}\psi,
    \qquad
    \psi\in C(M),\quad s\geq0.
\]
Normalized Riemannian volume is invariant under
\(P_s^{(q)}\). Since \(T_t\varphi\in C(M)\), the semigroup
property therefore yields
\[
\begin{aligned}
    m(t+s)
    =
    \int_MT_s(T_t\varphi)\,d\mu
    \geq
    \int_MP_s^{(q)}(T_t\varphi)\,d\mu=
    \int_MT_t\varphi\,d\mu=m(t),
    \qquad s,t\geq0.
\end{aligned}
\]
Thus \(m\) is nondecreasing.

By Theorem~\ref{thm:main} and \(\mu(M)=1\),
\[
    \lim_{t\to\infty}m(t)=\Et_G[\varphi].
\]
It follows that
\begin{equation}\label{eq:strict-upper-mean}
    \int_M\varphi\,d\mu
    =
    m(0)
    <
    m(t_*)
    \leq
    \Et_G[\varphi].
\end{equation}

{%
Repeating the argument for \(-\varphi\) yields
\begin{equation}\label{eq:strict-lower-mean}
    -\Et_G[-\varphi]
    <
    \int_M\varphi\,d\mu.
\end{equation}
Combining \eqref{eq:strict-upper-mean} and
\eqref{eq:strict-lower-mean} proves
\eqref{eq:strict-bracket}.
}
\end{proof}

\begingroup

\begin{corollary}[Strict comparison for covariances with different traces]
\label{cor:strict-different-traces}
Under Assumption~\ref{ass:G}, suppose that \(\Sigma\) contains two
matrices with different traces. For every \(\varphi\in B_b(M)\) that
is not equal to a constant \(\mu\)-almost everywhere,
\[
    -\Et_G[-\varphi]
    < \int_M \varphi\,d\mu
    < \Et_G[\varphi].
\]
\end{corollary}
\endgroup

\begin{proof}
Choose \(Q_-,Q_+\in\Sigma\) with
\(\tr Q_-<\tr Q_+\), and set \(q_\pm:=\tr Q_\pm/d\).
Averaging each matrix over \(O(d)\), as in Lemma~\ref{lem:scalar-covariance}, gives
\(q_-I_d,q_+I_d\in\Sigma\), with \(q_-<q_+\).
Let \(P_t\) denote the heat semigroup generated by
\(\tfrac12\Delta_M\). Since both constant covariances are admissible,
\[
    T_t\varphi
    \geq \max\{P_{q_-t}\varphi,P_{q_+t}\varphi\}
    \qquad\text{pointwise on }M.
\]
By invariance of \(\Et_G\) and the volume bracket in
Proposition~\ref{prop:volume-evolution}, for every \(t>0\),
\[
\begin{aligned}
    \Et_G[\varphi]
    &= \Et_G[T_t\varphi]
     \geq \int_M T_t\varphi\,d\mu \\
    &\geq \int_M
        \max\{P_{q_-t}\varphi,P_{q_+t}\varphi\}\,d\mu \\
    &= \int_M\varphi\,d\mu
       + \frac12
         \|P_{q_-t}\varphi-P_{q_+t}\varphi\|_{L^1(\mu)} .
\end{aligned}
\]
The last equality uses \(\max\{a,b\}=(a+b+|a-b|)/2\) and the
invariance of \(\mu\) under \(P_t\).

It remains to see why the last norm is positive. Since \(M\) is
connected and closed, the zero eigenspace of \(-\Delta_M\) consists
of the constants. Thus \(\varphi\), viewed in \(L^2(\mu)\), has a
nonzero component in an eigenspace with eigenvalue \(\lambda_k>0\).
On that component \(P_{q_-t}\) and \(P_{q_+t}\) act by the distinct
factors \(e^{-\lambda_k q_-t/2}\) and \(e^{-\lambda_k q_+t/2}\).
Hence the two heat evolutions differ on a set of positive
\(\mu\)-measure, proving the strict upper inequality. Applying the
same argument to \(-\varphi\) gives the strict lower inequality.

\end{proof}

{%
Example~\ref{ex:sphere-fixed-trace} shows why the trace hypothesis
in Corollary~\ref{cor:strict-different-traces} matters. In that example
all admissible covariances have the same trace, and both invariant
expectations of the height function equal its volume mean.}

\subsection{Example I: the circle \texorpdfstring{$S^1$}{S1}}
\label{sec:circle}

Identify \(S^1\) with \(\R/(2\pi\mathbb Z)\), equipped with
the standard unit-circle metric. Functions on \(S^1\) are
identified with \(2\pi\)-periodic functions on \(\R\). In angular
coordinates,
\[
    \Delta_{S^1}=\partial_{xx},
    \qquad
    \mu(dx)=\frac{dx}{2\pi}.
\]
For \(\varphi\in B_b(S^1)\), write
\[
    m(\varphi)
    :=
    \int_{S^1}\varphi\,d\mu
    =
    \frac1{2\pi}\int_0^{2\pi}\varphi(x)\,dx.
\]

For \(0<\underline\sigma\leq\overline\sigma\), the
one-dimensional volatility-uncertainty operator is
\[
    G(a)
    =
    \frac12
    \left[
        \overline\sigma^2a^+
        -
        \underline\sigma^2a^-
    \right],
    \qquad a\in\R.
\]
For continuous initial functions \(\varphi\), the function
\(u(t,x):=T_t\varphi(x)\) solves
\begin{equation}\label{eq:circle-PDE}
    \partial_tu
    =
    \frac12
    \left[
        \overline\sigma^2(u_{xx})^+
        -
        \underline\sigma^2(u_{xx})^-
    \right],
    \qquad t>0,
\end{equation}
in the viscosity sense, with
\[
    u(0,x)=\varphi(x),
    \qquad
    u(t,x+2\pi)=u(t,x).
\]

{Feng and Zhao \cite{FengZhao2021} established ergodicity
on \(S^1\). Zhao and Zhao proved uniform exponential convergence by
coupling in \cite[Section~4.1, proof of Theorem~4.2]{ZhaoZhao2026}.
They also obtained the evolution of the periodic
mean, its right derivative at zero, the integrated correction and the
strict two-sided comparison under strict volatility uncertainty
\cite[Section~4.1, equations~(4.11)--(4.14)]{ZhaoZhao2026}.
{%
For \(\varphi(x)=\cos x\), equation~(4.14) of that paper gives
\(-\Et_G[-\varphi]<0<\Et_G[\varphi]\), since the normalized
Lebesgue mean of \(\varphi\) is zero (see also
Example~\ref{example6.8}). Thus under strict volatility uncertainty
the cosine gives a counterexample to both the identification with the
Lebesgue mean in \cite[Remark~4.4(i)]{FengZhao2021} and the assertion
in \cite[Proposition~4.5(ii)]{FengZhao2021} that every bounded Borel
function of the stationary coordinate at time zero has equal lower and
upper expectations. The positive right derivative at zero in
Example~\ref{example6.8} also shows that, under strict volatility
uncertainty, the finite-time mean \(m(T_\delta\varphi)\) in
\cite[Theorem~4.3, equation~(4.6)]{FengZhao2021} depends on \(\delta\).
Corollary~\ref{thm:ergodic} proves ergodicity
directly on the completion of the bounded Borel cylinder functions.}
The following specialization recovers the convergence estimate from
the manifold Harnack inequality and the comparison from the volume
defect formula.}

\begin{theorem}
\label{thm:circle}
Assume \(0<\underline\sigma\leq\overline\sigma\).
Then the \(G\)-Brownian semigroup on \(S^1\) has a unique
invariant sublinear expectation \(\Et_G\) on \(B_b(S^1)\).
There exist constants \(C\geq1\) and \(\gamma>0\), depending
only on \(\underline\sigma\) and \(\overline\sigma\), such that
\[
    \|T_t\varphi-\Et_G[\varphi]\|_\infty
    \leq
    Ce^{-\gamma t}\osc(\varphi),
    \qquad
    t\geq0,\quad \varphi\in B_b(S^1).
\]
{The associated stationary system is ergodic on the
canonical domain of Lemma~\ref{lem:stationary-borel-cylinders}.}

If \(\underline\sigma=\overline\sigma\), then
\(\Et_G=m\) on \(C(S^1)\). If
\(\underline\sigma<\overline\sigma\), then for every
\(\varphi\in B_b(S^1)\) that is not equal to a constant Lebesgue-almost
everywhere,
\[
    -\Et_G[-\varphi]
    <
    m(\varphi)
    <
    \Et_G[\varphi].
\]
\end{theorem}

\begin{proof}
The circle \(S^1\) is connected, compact and without boundary.
Its covariance set
\[
    \Sigma
    =
    \{rI_1:
      \underline\sigma^2\leq r\leq\overline\sigma^2\}
\]
satisfies Assumption~\ref{ass:G} with
\(\lambda=\underline\sigma^2\) and
\(\Lambda=\overline\sigma^2\). The existence, uniqueness and
exponential estimate therefore follow from
Theorem~\ref{thm:main}. The ergodicity assertion on the stated
canonical domain follows from Corollary~\ref{thm:ergodic}.

If \(\underline\sigma=\overline\sigma\), the covariance set is
a singleton. Since normalized Riemannian volume on \(S^1\)
is normalized Lebesgue measure, Theorem~\ref{thm:volume-iff-linear}
gives \(\Et_G=m\) on \(C(S^1)\).

If \(\underline\sigma<\overline\sigma\), the covariance set contains
the two matrices \(\underline\sigma^2 I_1\) and
\(\overline\sigma^2 I_1\) with different traces. The strict inequalities
therefore follow from Corollary~\ref{cor:strict-different-traces}, using
the identification of normalized Riemannian volume with \(m\).
\end{proof}

Let \(0<\alpha<1\), \(\varphi\in C^{2,\alpha}(S^1)\), and put
\[
    u(t,x):=T_t\varphi(x).
\]
Then \eqref{eq:scalar-mean-evolution} gives, for \(t>0\),
\[
    \frac{d}{dt}m(u(t,\cdot))
    =
    \frac{\overline\sigma^2-\underline\sigma^2}{4\pi}
    \int_0^{2\pi}(u_{xx}(t,x))^+\,dx.
\]
Moreover, \eqref{eq:scalar-limit-representation} becomes
\[
    \Et_G[\varphi]
    =
    m(\varphi)
    +
    \int_0^\infty
    \left[
        \frac{\overline\sigma^2-\underline\sigma^2}{4\pi}
        \int_0^{2\pi}(u_{xx}(t,x))^+\,dx
    \right]dt.
\]
The nonnegative correction integral is finite.

\begin{example}[The cosine function]\label{example6.8}
Suppose \(\underline\sigma<\overline\sigma\), and take
\(\varphi(x)=\cos x\). Then
\[
    m(\varphi)=0,
    \qquad
    \varphi''(x)=-\cos x,
    \qquad
    \int_0^{2\pi}(\varphi''(x))^+\,dx=2.
\]
By the uniform generator limit
\eqref{eq:generator-smooth},
\[
\begin{aligned}
    \left.\frac{d}{dt}\right|_{t=0+}m(T_t\varphi)
    =
    \frac1{2\pi}\int_0^{2\pi}G(\varphi''(x))\,dx=
    \frac{\overline\sigma^2-\underline\sigma^2}{2\pi}
    >0.
\end{aligned}
\]
Thus \(m\) is not invariant: invariance would require
\(m(T_t\varphi)=m(\varphi)\) for every \(t\geq0\).
Furthermore, Corollary~\ref{cor:strict-mean} gives
\[
    \Et_G[\varphi]>0=m(\varphi).
\]
Hence the invariant expectation differs from normalized
Lebesgue integration even on smooth functions.
\end{example}

\subsection{Example II: the sphere \texorpdfstring{$S^2$}{S2}}
\label{sec:sphere}

Let
\[
    S^2:=\{x\in\R^3:|x|=1\}
\]
carry its induced round metric \(g\), and let
\[
    \mu_{S^2}=\frac{dS}{4\pi}
\]
be normalized surface area. This is the normalized Riemannian
volume for the unit sphere.

Since the tangent spaces are two-dimensional, let
\(\Sigma\subset\mathbb S_+(2)\) satisfy
Assumption~\ref{ass:G}. The intrinsic \(G\)-Brownian motion
is obtained by solving the horizontal equation on \(O(S^2)\)
and projecting to \(S^2\). For \(\varphi\in C(S^2)\),
the function \(u(t,x):=T_t\varphi(x)\) solves
\[
    \partial_tu=G(\Hess_{S^2}u),
    \qquad
    u(0,\cdot)=\varphi,
\]
in the viscosity sense.

\begin{theorem}
\label{thm:S2}
Under Assumption~\ref{ass:G}, the intrinsic \(G\)-Brownian
semigroup on \(S^2\) has a unique invariant sublinear
expectation \(\Et_G\) on \(B_b(S^2)\).
There exist constants \(C\geq1\) and \(\gamma>0\) such that
\[
    \|T_t\varphi-\Et_G[\varphi]\|_\infty
    \leq
    Ce^{-\gamma t}\osc(\varphi),
    \qquad
    t\geq0,\quad \varphi\in B_b(S^2).
\]
{The associated stationary system is ergodic on the
canonical domain of Lemma~\ref{lem:stationary-borel-cylinders}.}

{For every \(\varphi\in B_b(S^2)\), normalized surface area lies}
between the lower and upper invariant expectations:
\begin{equation}\label{eq:S2-bracket}
    -\Et_G[-\varphi]
    \leq
    \int_{S^2}\varphi\,d\mu_{S^2}
    \leq
    \Et_G[\varphi].
\end{equation}
Moreover,
\[
    \Et_G[\varphi]
    =
    \int_{S^2}\varphi\,d\mu_{S^2}
    \qquad
    \text{for every }\varphi\in C(S^2)
\]
if and only if
\[
    \Sigma=\{qI_2\}
\]
for some \(q\in[\lambda,\Lambda]\), or equivalently,
\[
    G(A)=\frac q2\tr A,
    \qquad A\in\mathbb S(2).
\]
\end{theorem}

\begin{proof}
The unit round sphere is connected, compact and without
boundary. Thus Theorem~\ref{thm:main} gives existence,
uniqueness and exponential uniform convergence.
The bracket \eqref{eq:S2-bracket} follows from
Proposition~\ref{prop:volume-evolution}, since
\(\mu_{S^2}\) is normalized Riemannian volume.
The characterization of equality follows from
Theorem~\ref{thm:volume-iff-linear}.

{Canonical ergodicity follows from
Corollary~\ref{thm:ergodic} applied to \(M=S^2\).}
\end{proof}

\begin{example}
Let \(\Sigma\) be the scalar covariance family
\eqref{eq:scalar-Sigma} with \(d=2\) and
\(0<\underline\sigma<\overline\sigma\). Set
\[
    \varphi(x):=x_3=\cos\vartheta,
\]
where \(\vartheta\in[0,\pi]\) is colatitude.
This is a globally smooth, nonconstant function on \(S^2\).

Let \(\mathbf e_3=(0,0,1)\). Its spherical gradient is
\[
    \operatorname{grad}_{S^2}\varphi
    =
    \mathbf e_3-\varphi x.
\]
Differentiating in a tangent direction \(v\in T_xS^2\) and
projecting onto \(T_xS^2\) gives
\[
    \nabla_v\operatorname{grad}_{S^2}\varphi
    =
    -\varphi v.
\]
Consequently,
\[
    \Hess_{S^2}\varphi=-\varphi g,
    \qquad
    \Delta_{S^2}\varphi=-2\varphi.
\]

In spherical coordinates,
\(dS=\sin\vartheta\,d\vartheta\,d\psi\).
Thus, for every continuous \(F:[-1,1]\to\R\),
\[
\begin{aligned}
    \int_{S^2}F(x_3)\,d\mu_{S^2}
    &=
    \frac12\int_0^\pi
    F(\cos\vartheta)\sin\vartheta\,d\vartheta=
    \frac12\int_{-1}^1F(z)\,dz.
\end{aligned}
\]
In particular,
\[
    \int_{S^2}\varphi\,d\mu_{S^2}=0,
\]
and
\[
    \int_{S^2}(\Delta_{S^2}\varphi)^+\,d\mu_{S^2}
    =
    \frac12\int_{-1}^0(-2z)\,dz
    =
    \frac12.
\]

By the uniform generator limit
\eqref{eq:generator-smooth} and the scalar form of \(G\),
\[
\begin{aligned}
    \left.\frac{d}{dt}\right|_{t=0+}
    \int_{S^2}T_t\varphi\,d\mu_{S^2}
    &=
    \int_{S^2}G(\Hess_{S^2}\varphi)\,d\mu_{S^2}\\
    &=
    \frac{\overline\sigma^2-\underline\sigma^2}{2}
    \int_{S^2}(\Delta_{S^2}\varphi)^+\,d\mu_{S^2}\\
    &=
    \frac{\overline\sigma^2-\underline\sigma^2}{4}
    >0,
\end{aligned}
\]
where we used
\(\int_{S^2}\Delta_{S^2}\varphi\,d\mu_{S^2}=0\).

Hence normalized surface-area integration is not invariant.
Moreover, Corollary~\ref{cor:strict-mean} gives
\[
    -\Et_G[-\varphi]
    <
    0
    <
    \Et_G[\varphi].
\]
Thus the invariant expectation differs from normalized
surface-area integration even on smooth functions.
\end{example}

{%
\begin{example}[Equality for the sphere height under anisotropic uncertainty]
\label{ex:sphere-fixed-trace}
On the same round sphere, consider the height function \(h(x)=x_3\).
Fix \(0<c<q\) and take the convex hull of the orthogonal orbit
\[
 D=\operatorname{diag}(q-c,q+c),\qquad
 \Sigma=\operatorname{conv}\{RDR^{\mathsf T}:R\in O(2)\}.
\]
This compact convex set is orthogonally invariant. It contains both
\(D\) and the matrix with its diagonal entries interchanged, so it is
not a singleton. Every \(Q\in\Sigma\) satisfies
\((q-c)I_2\leq Q\leq(q+c)I_2\) and \(\tr Q=2q\).
In particular, for every real \(a\),
\[
 G(aI_2)=\tfrac12\sup_{Q\in\Sigma}a\,\tr Q=qa.
\]

The preceding calculation gives \(\Hess_{S^2}h=-hg\). For each
\(\psi\in\{h,-h\}\), the function \(u(t,x)=e^{-qt}\psi(x)\)
therefore satisfies \(\Hess_{S^2}u=-ug\) and
\[
 G(\Hess_{S^2}u)=-qu=\partial_t u,\qquad u(0,\cdot)=\psi.
\]
Uniqueness for \eqref{eq:manifold-PDE} gives \(T_t\psi=e^{-qt}\psi\)
for both choices of \(\psi\). Passing to the limit, and using the
vanishing surface-area mean of the height, yields
\[
 -\Et_G[-h]=\int_{S^2}h\,d\mu_{S^2}=\Et_G[h]=0.
\]
Thus equality holds for the nonconstant function \(h\), although
Theorem~\ref{thm:volume-iff-linear} implies that \(\Et_G\) is nonlinear
on \(C(S^2)\). For the same function \(h\),
Corollary~\ref{cor:strict-mean} gives strict inequalities when the
covariance matrices range over a nontrivial scalar interval.
\end{example}
}

\phantomsection
\addcontentsline{toc}{section}{Acknowledgements}
\begin{acks}
H.~Z. acknowledges support from the EPSRC Established Career Fellowship
(EP/S005293/2).
\end{acks}
\section*{AI declarations}
{During the preparation of this work, both authors used
ChatGPT (OpenAI) to audit the manuscript and suggest improvements. The research, ideas, 
mathematical results and arguments originated with the authors.  All
AI-assisted material was independently reviewed, verified and revised
by the authors, who take full responsibility for the content of the
manuscript.}

\end{document}